%% file: champions_paper.tex
\documentclass[11pt]{amsart}
\usepackage[T1]{fontenc}
\usepackage[utf8]{inputenc}
\usepackage{amsmath,amssymb}
\usepackage{longtable,booktabs}
\usepackage{graphicx}
\usepackage{float}
\usepackage[hmargin=1.4in,vmargin=1.15in]{geometry}
\usepackage{microtype}
\makeatletter
\renewcommand{\@captionfont}{\normalfont\small}
\AtBeginDocument{\advance\skip\footins 11\p@ \advance\skip\footins -\footnotesep \skip\@mpfootins=\skip\footins}
\renewcommand{\footnoterule}{\kern-11.4\p@\kern\footnotesep\hrule\@width 5pc\kern11\p@\kern-\footnotesep}
\g@addto@macro\@adjustvertspacing{\abovedisplayskip=.55\baselineskip plus .25\baselineskip minus .15\baselineskip\belowdisplayskip=\abovedisplayskip\belowdisplayshortskip=\belowdisplayskip}
\makeatother

\newcommand{\half}{\tfrac12}
\newcommand{\frontier}{2^{59}}
\newcommand{\frontierapprox}{5.76\cdot 10^{17}}

\numberwithin{equation}{section}
\newtheorem{theorem}[equation]{Theorem}
\newtheorem{lemma}[equation]{Lemma}
\newtheorem{corollary}[equation]{Corollary}
\theoremstyle{remark}
\newtheorem{remark}[equation]{Remark}
\DeclareMathOperator{\Real}{Re}
\DeclareMathOperator{\Imag}{Im}
\newcommand{\Lam}{\Lambda}

\begin{document}

\title[Zeta champions]{Champions of the Riemann zeta function}

\author[J.B. Conrey]{J. Brian Conrey}
\address{Joyful Math Foundation}
\email{brian@joyfulmath.org}
 
\author[D. Farmer]{David Farmer}
\address{Joyful Math Foundation}
\email{david@joyfulmath.org}

\author[G. Hiary]{Ghaith Hiary}
\address{Department of Mathematics, The Ohio State University, 231 West 18th Ave, Columbus, OH 43210, USA}
\email{hiary.1@osu.edu}

\author[S. Looi]{Sam Looi}
\address{Caltech}
\email{s.looi9309@gmail.com}

\author[A. Pearce-Crump]{Andrew Pearce-Crump} 
\address{School of Mathematics, University of Bristol, Fry Building, Woodland Road, Bristol, BS8 1UG, United Kingdom} 
\email{andrew.pearce-crump@bristol.ac.uk}

\author[M. Rubinstein]{Michael Rubinstein}
\address{Pure Mathematics, University of Waterloo}
\email{mrubinst@uwaterloo.ca}

\author[A. Stahura]{Anthony Stahura}
\address{Independent}
\email{anthony@stahura.net}

\author[P. Stahura]{Paul Stahura}
\address{Independent}
\email{paul+zeta@stahura.net}

\date{December 23, 2026}

\begin{abstract}
A \emph{zeta champion} is a local maximum $t>0$ of $|\zeta(\half+it)|$ at which the value exceeds every
earlier value. Assuming the Riemann Hypothesis, we compute the complete list of zeta champions with
$t<\frontier\approx\frontierapprox$.
There are $237$ of them, the largest being $|\zeta(\half+it)|=1423.4498\ldots$ at
$t\approx 3.78\cdot 10^{17}$.
We compare the size and the number of the champions with the Farmer--Gonek--Hughes conjecture and with a model of
independent Gaussian peaks. We also observe that $\zeta(\half+it)$ is nearly real and positive at the champions.
Moreover, the average of $\zeta(\half+it)$ around the champions resembles $\zeta(\half+it)$ around $t=0$, apart from a large central peak.
\end{abstract}

\renewcommand{\shortauthors}{J.B. Conrey et al.}
\maketitle

\section{Introduction}\label{sec:intro}
The Riemann zeta function is defined for $\Real(s)>1$ by the Dirichlet series and the Euler product~\cite[\S1.1]{Titchmarsh}
\[
\zeta(s)=\sum_{m=1}^{\infty}\frac{1}{m^{s}}=\prod_{p}\Bigl(1-\frac{1}{p^{s}}\Bigr)^{-1},
\]
where $p$ runs over the primes.
It continues analytically to the whole complex plane except for a simple pole at $s=1$, and it satisfies the functional equation~\cite[\S2.1]{Titchmarsh}
\[
\pi^{-s/2}\,\Gamma\Bigl(\frac{s}{2}\Bigr)\zeta(s)=\pi^{-(1-s)/2}\,\Gamma\Bigl(\frac{1-s}{2}\Bigr)\zeta(1-s),
\]
where $\Gamma$ is the Gamma function and both sides are meromorphic functions of $s$, with simple poles at $s=0$ and $s=1$.
The zeros of $\zeta(s)$ in the strip $0<\Real(s)<1$ are called the nontrivial zeros.
The Riemann Hypothesis (RH) is the statement that they all lie on the critical line $\Real(s)=\half$.

The Riemann--Siegel theta function and Hardy's function~\cite[\S6.5]{Edwards} are
\[
\theta(t)=\Imag\log\Gamma\!\left(\tfrac14+\tfrac{it}{2}\right)
          -\tfrac t2\log\pi,
\qquad
Z(t)=e^{i\theta(t)}\zeta(\half+it),
\]
where we choose the continuous branch of $\log\Gamma$ that is real at $t=0$.
The functional equation implies that $Z(t)$ is real for real $t$.
Since $\theta(t)$ is well understood, $\zeta(\half+it)$ can be studied through the real function $Z(t)$.
This function changes sign at each simple critical zero of $\zeta(\half+it)$, which conjecturally is all zeros.
Also, since $\theta(t)$ is real,
\[
|Z(t)|=|\zeta(\half+it)|.
\]

\begin{figure}[t]
\centering
\includegraphics{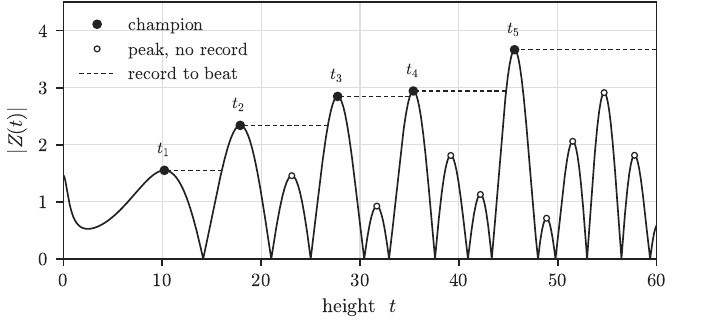}
\caption{The function $|Z(t)|$ for $0\le t\le 60$. The filled circles mark the first five champions $t_1,\dots,t_5$, and the open circles mark the other peaks.}
\label{fig:first}
\end{figure}

We call $t>0$ a \emph{zeta champion}, or simply a \emph{champion}, if $|Z|$ has a local maximum at $t$ and $|Z(t)|>|Z(u)|$ for every $0\leq u<t$.
On RH, $|Z|$ is unimodal between consecutive distinct positive zeros (Lemma~\ref{B:lem:concave}, which extends an argument of Edwards~\cite[\S8.3]{Edwards}), so it has exactly one peak between them.
Therefore, the search for champions is a search for records among these peaks and the one peak below the first zero.
That peak is the first champion, $t_1=10.21207\ldots$, where $Z(t_1)=-1.55247\ldots$.
Figure~\ref{fig:first} shows $t_1$ and the next four champions.

By a theorem of Selberg (unpublished; see Tsang~\cite[Theorem~6.1]{Tsang84}), $\log|Z(t)|$ is asymptotically normal with mean $0$ and variance $\tau(t):=\tfrac12\log\log t$.
Selberg's theorem is silent, however, about the far upper tail of the distribution, where $\log|Z(t)|/\sqrt{\tau(t)}$ grows with $t$.
The champions are the successive endpoints of that far tail.

We are interested in where the champions occur as we move up the critical line, and how large each new record is.
In other words, we study the growth of the maximum
\[
M(T):=\max_{0\le t\le T}|Z(t)|.
\]
The precise order of growth of $M(T)$ is not known, even with RH.
What is known is that, as $T\to\infty$,
\[
\Bigl(\sqrt2+o(1)\Bigr)\sqrt{\frac{\log T\,\log\log\log T}{\log\log T}}\le\log M(T)\le\Bigl(\frac{\log 2}{2}+o(1)\Bigr)\frac{\log T}{\log\log T}.
\]
The upper bound holds on RH and is due to Chandee and Soundararajan~\cite{CS}.
The lower bound does not depend on RH and is due to de la Bret\`eche and Tenenbaum~\cite{BT}, who adapted the method of Bondarenko and Seip~\cite{BS}, a refinement of the resonance method of Soundararajan~\cite{SoundExtreme}.
As for the precise order of growth, Farmer, Gonek and Hughes (FGH)~\cite{FGH} conjecture that, as $T\to\infty$,
\begin{equation}\label{eq:FGH}
\log M(T)\sim\sqrt{\frac12\log T\log\log T}.
\end{equation}

Our main result, Theorem~\ref{thm:main}, gives the value of $M$ at each champion below $\frontier$.

\begin{theorem}\label{thm:main}
On RH, the following holds.
There are exactly $237$ champions with $t<\frontier$.
Table~\ref{tab:all} lists them as $t_1<t_2<\dots<t_{237}$ and gives the first $25$ significant digits of each $t_n$ and of each $Z(t_n)$.
The last champion on our list is $t_{237}=3.7798\ldots\cdot 10^{17}$, with
\[
\max_{0\le t<\frontier}|Z(t)|=|Z(t_{237})|=1423.4498\ldots .
\]
\end{theorem}

\begin{figure}[ht]
\centering
\includegraphics{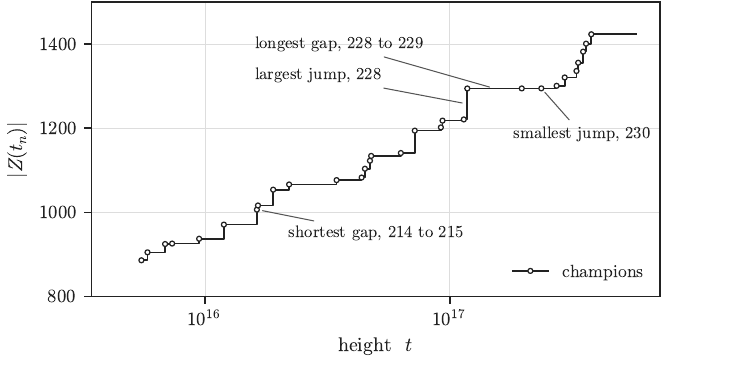}
\caption{The record of $|Z(t)|$ against $t$ (on a logarithmic scale), for the largest $30$ champions with
$t<\frontier$. The circles mark the champions. The labels mark the largest and the smallest jump $|Z(t_n)|-|Z(t_{n-1})|$ of the record, and the longest and the shortest gap $\log(t_n/t_{n-1})$ between successive champions, among these $30$ champions.}
\label{fig:staircase}
\end{figure}

The record among completed peaks stays constant between consecutive champions, so the records form a staircase.
Figure~\ref{fig:staircase} shows this staircase for the last $30$ champions.
For instance, $|Z(t_n)|$ first exceeds $1000$ at $n=214$, where $t_{214}=1.6281\ldots\cdot 10^{16}$ and $|Z(t_{214})|=1006.3916\ldots$.
As another example, among the last $30$ champions, the longest gap between successive champions, labeled in Figure~\ref{fig:staircase}, occurs between the 228th and the 229th.
Between them $t$ grows by a factor of about $1.67$, from $1.18\cdot10^{17}$ to $1.97\cdot10^{17}$, yet the record rises only from $1294.53$ to $1294.72$.
Over all $237$ champions, the longest gap measured by $\log(t_n/t_{n-1})$ is between the 71st and the 72nd, where $t$ grows by a factor of about $1.85$.

Champions were studied before, under the name of increasingly large extrema, by Kotnik~\cite{Kotnik}.
He determined all of them for $t\le 10^{6}$ and searched for them up to $10^{13}$.
Above $10^{6}$ his search was restricted to neighborhoods of the points $2k\pi/\log 2$ with $k$ a positive integer.
Above $10^{9}$ his search was further restricted to the points for which $k\log p/\log 2$ is close to an integer for each prime $3\le p\le 17$.
In both cases, the search was not exhaustive.

Our list confirms Kotnik's for $t\le 10^{9}$.
Between $10^{9}$ and $10^{13}$, it contains $55$ of his $62$ values, shows that the other seven are not champions, and adds eight champions, namely $t_{128}$, $t_{141}$, $t_{152}$ and $t_{157},\dots,t_{161}$.
Much larger values of $|Z|$ are known at far greater heights from other targeted searches by Odlyzko~\cite{Odlyzko}, by Bober and Hiary~\cite{BoberHiary}, and by Tihanyi, Kov\'acs and Kov\'acs~\cite{TKK}, but such searches are not able to identify champions.

The list of champions in Theorem~\ref{thm:main} leads to several numerical findings, which we describe in Sections~\ref{sec:size} and~\ref{sec:anatomy}.
The champions are more numerous, and much smaller, than a model of independent Gaussian peaks predicts.
The Farmer--Gonek--Hughes conjecture~\eqref{eq:FGH} describes their size far better, although the champions stay below its main term.
At these champions, $\zeta(\half+it)$ is nearly real and positive.
Moreover, the average of $\zeta(\half+it)$ around the champions resembles $\zeta(\half+it)$ around $t=0$, apart from a large central peak (see Figure~\ref{fig:almostperiod}).

Our computation, described in the appendices, rests on three tools.
\begin{enumerate}
\item An explicit inequality, Theorem~\ref{A:thm:T4p}, which on RH bounds $\log|\zeta(\half+it)|$ in terms of a sum over the prime powers up to a parameter $x$.
Theorem~\ref{A:thm:T4p} sharpens a theorem of Simoni\v{c}~\cite{Simonic} (an explicit version of a proposition of Soundararajan~\cite{SoundMoments}) and is not far from sharp at the champions.
With $x=10^{4}$, for example, its bound for $|\zeta(\half+it_n)|$ does not exceed the true value by more than $35\%$ at any of the champions $t_n\ge 100$.
\item An elementary bound, Lemma~\ref{B:lem:twopt}, which bounds a function on an interval by its values at the two endpoints and a bound for its second derivative.
\item The Riemann--Siegel formula with the explicit remainder of Gabcke~\cite{Gabcke}.
\end{enumerate}
The first two tools let us discard almost every interval without computing $Z$ on it (Appendix~\ref{app:impl}), and the third tool lets us examine the intervals that remain.
When an interval may contain a champion, we use the Riemann--Siegel formula to locate the zeros of $Z$ in and around this interval and Turing's method~\cite{Lehman,Turing} to certify that no zero has been missed.
Since, on RH, $|Z|$ has a unique local maximum between consecutive distinct positive zeros (Lemma~\ref{B:lem:concave}), this enables us to isolate the champion.

We compute the sums in Theorem~\ref{A:thm:T4p} and the values of $Z$ in floating-point arithmetic.
To account for rounding errors, we add explicit worst-case allowances to the right sides of the bounds.
We certify the digits in Table~\ref{tab:all} with interval arithmetic (Appendix~\ref{app:impl}).

\section{The size and the number of the champions}\label{sec:size}
On RH, and if the zeros are simple, the number of peaks of $|Z(t)|$ below $T$ is either $N(T)$ or $N(T)+1$, where $N(T)$ is the number of zeros of $\zeta(s)$ with $0<\Imag(s)<T$.
We have~\cite[\S6.6]{Edwards}
\[
N(T)=\frac{\theta(T)}{\pi}+1+S(T),
\]
where, for $T$ not the ordinate of a zero,
\[
S(T):=\frac{1}{\pi}\Imag\int_{2}^{1/2+iT}\frac{\zeta'}{\zeta}(s)\,ds,
\]
with the integral taken along the segments from $2$ to $2+iT$ and from $2+iT$ to $\half+iT$.
So $S(T)$ is $\pi^{-1}$ times the argument of $\zeta(\half+iT)$ obtained by continuous variation along these segments, starting with $\arg\zeta(2)=0$.

It is known that $S(T)=O(\log T)$.
There are several explicit versions of this estimate.
These include the bound $|S(T)|\le 0.1095\log T+0.2042\log\log T+3.0305$ for $T\ge e$, due to Hasanalizade, Shen and Wong~\cite[Corollary~1.4]{HSW}.

If $T=\frontier$, for instance, then the main term $\theta(T)/\pi+1$ is $3.4916\ldots\cdot 10^{18}$, whereas $|S(T)|<9$, so the main term is much larger.

A basic model for studying the champions treats the peaks of $|Z(t)|$ as independent random variables.
More specifically, in view of Selberg's theorem (Section~\ref{sec:intro}), it is reasonable to try to model the logarithms of the peaks at height $t$ as independent normal random variables with mean $0$ and variance $\tau(t)$.\footnote{For the peaks we computed, the mean and variance of the logarithms are larger than these values. For example, the logarithms of the $52{,}045{,}097$ peaks with $10^{15}<t<10^{15}+10^{7}$ have mean $0.294$ and variance $1.948$, whereas the model has mean $0$ and variance $\tau(10^{15})=1.771$. These differences arise because Selberg's theorem concerns $|Z(t)|$ at typical points $t$, not at peaks, and determines the variance only to leading order~\cite{KS}. Even if we increased the mean and variance of the Gaussian model by these differences, the conclusions we draw from this model would not change. Specifically, the bound~\eqref{eq:recordbound} for the expected number of records below $T=\frontier$ would stay the same, and the prediction for $M(T)$ stated after~\eqref{eq:gauss} would only get larger, increasing from about $2\cdot 10^{5}$ to about $4\cdot 10^{5}$.}
This model, however, predicts far fewer champions than we find.

To see this, note that among $j$ independent samples from a common continuous distribution (normal or not), each is equally likely to be the largest.
So the $j$th sample is a record with probability $1/j$. Thus, the expected number of records among the first $K$ samples is
\[
\sum_{j=1}^{K}\frac1j=\log K+\gamma_E+O\Bigl(\frac1K\Bigr),\qquad \gamma_E=0.5772\ldots.
\]

In our model, though, the peaks do not come from a common distribution, since their variance $\tau(t)$ increases with $t$, albeit very slowly.
Even so, a champion at height $t$ must exceed all the peaks below it in $[t/4,t)$, whose number is at least $N(t)-N(t/4)-1\ge 3N(t)/4-1$.
If we simply treat these peaks as having the same variance, which they nearly do, then the peak at $t$ exceeds all of them with probability at most $4/(3N(t))$.
Strictly, however, we should account for the peak at $t$ having a slightly larger variance than the peaks below it, since the larger variance raises this probability by a small amount.
To quantify the increase, we numerically approximate the record-probability integral~\eqref{eq:recordprob}, after restricting the product in it to the peaks in $[t/4,t)$.
We find that the probability that the peak at $t$ exceeds all the peaks in that interval stays well below $2/N(t)$ for $t<\frontier$.
Hence, the expected number of records below $T=\frontier$ in this model is less than
\begin{equation}\label{eq:recordbound}
2\sum_{j=1}^{N(T)}\frac1j=2\log N(T)+2\gamma_E+O\Bigl(\frac{1}{N(T)}\Bigr),
\end{equation}
which is just under $87$.
Our heuristic bound thus significantly underestimates the actual number of champions below $T=\frontier$, which is $237$.

In the limit $T\to\infty$, the expected number of records below $T$ in the Gaussian model is in fact asymptotic to $\log T$ (Appendix~\ref{app:records}).
Therefore, the heuristic bound~\eqref{eq:recordbound}, which is asymptotic to $2\log T$, is itself an overestimate.
At $T=\frontier$, extending our earlier numerical computation with~\eqref{eq:recordprob} suggests that the expected number of records in the Gaussian model is about $55$, rather than $87$. So the model predicts even fewer champions than the bound~\eqref{eq:recordbound} indicates.

\begin{figure}[ht]
\centering
\includegraphics{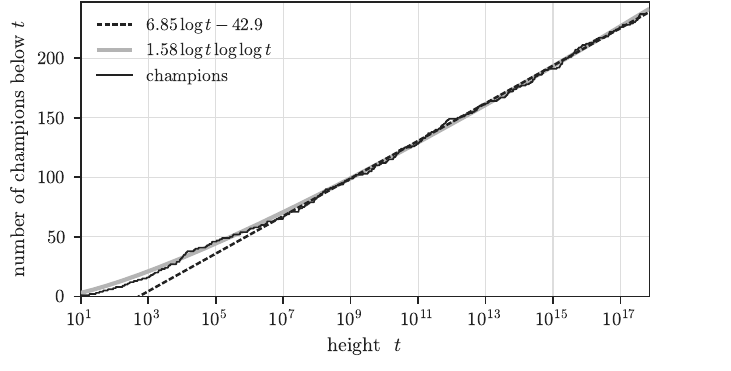}
\caption{The number of champions below $t$ against $t$ (on a logarithmic scale), for the $237$ champions with
$t<\frontier$. The dashed line is a least-squares fit over the champions of height $t>10^{6}$, and the gray curve a least-squares fit over
all the champions.}
\label{fig:count}
\end{figure}

Still, it is natural to fit a function of the form $a_1\log t+a_2$ to the counting function of the champions.
Using a logarithmic scale in $t$, such a function becomes a line. Figure~\ref{fig:count} shows the line resulting from a least-squares fit over the champions in the range $t>10^{6}$. We did not include the champions with $t < 10^6$ because the slight bend in the counting function in that region makes any line a poor fit. Perhaps at these heights the asymptotic behavior has not yet set in. 

We also experimented with fitting a least-squares curve of the form $a_3\log t\log\log t$ to the counting function. This form is simpler since it has one parameter, and it can accommodate the range below $10^{6}$ as well.
Figure~\ref{fig:count} shows the resulting curve.  In any case, the line and the curve are almost indistinguishable when $t\gtrsim 10^{7}$.

The champions are also smaller in size than predicted by the Gaussian model.
Among $K$ independent normal random variables with mean $0$ and a common variance $\tau(T)$, the largest is
\[
\sim\sqrt{2\tau(T)\log K},\qquad K\to\infty.
\]
Since $\tau(t)$ hardly changes for $T/2\le t\le T$, one could treat the variance as constant over that range.
Under this assumption, and using $K=N(T)-N(T/2)$, this model then predicts that the logarithm of the largest peak in $[T/2,T]$ is
\begin{equation}\label{eq:gauss}
\sim\sqrt{\log T\log\log T},\qquad T\to\infty.
\end{equation}
When $T=\frontier$, for instance, this model puts $M(T)$ at about $2\cdot 10^{5}$. The true value of $M(T)$, however, is two orders of magnitude smaller, equal to 
 $|Z(t_{237})|=1423.4498\ldots$. 

\begin{figure}[ht]
\centering
\includegraphics{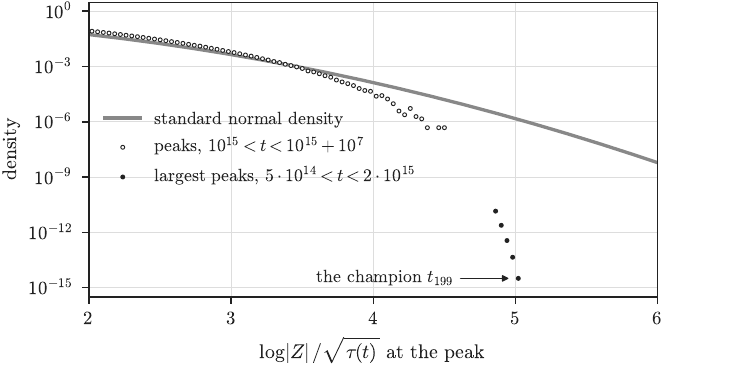}
\caption{The density of $\log|Z|/\sqrt{\tau(t)}$ at the peaks of $|Z(t)|$, in bins of width $0.04$, compared with the standard normal density of the Gaussian model. The open circles are computed from all the $52{,}045{,}097$ peaks with $10^{15}<t<10^{15}+10^{7}$. The filled circles are computed from the peaks with $5\cdot10^{14}<t<2\cdot10^{15}$ and $|Z(t)|\ge 0.76\,M(t)$, which our search recorded. In both cases, the number of peaks in each bin is divided by the bin width and by the number of all the peaks in that range of $t$.}
\label{fig:density}
\end{figure}

In short, the Gaussian model is inaccurate at the tail of the distribution of $\log |Z|$, which is where the champions occur.
Figure~\ref{fig:density} illustrates this inaccuracy using our data around $t=10^{15}$.
The density of the peaks stays within a factor of $2$ of the normal density up to about $3.5$ standard deviations.
But farther out in the tail, it falls much faster, and near the champions it is smaller than the normal density by a factor of more than $10^{5}$.

\begin{figure}[ht]
\centering
\includegraphics{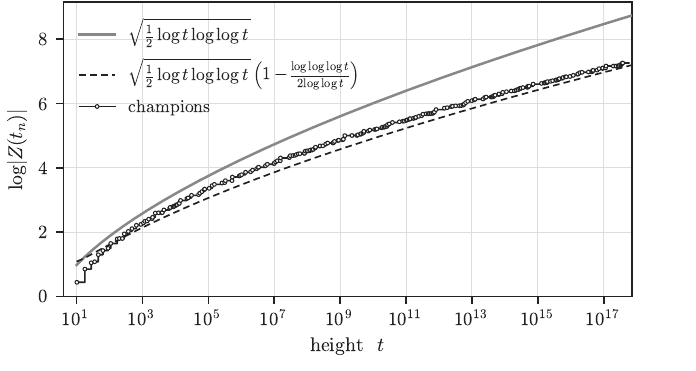}
\caption{Growth of the logarithm of the record of $|Z(t)|$ against $t$ (on a logarithmic scale), for the
$237$ champions with $t<\frontier$. The gray curve is the right side of~\eqref{eq:FGH}, the main term of the Farmer--Gonek--Hughes conjecture~\cite{FGH} for $\log M(T)$. The dashed curve is the right side of~\eqref{eq:FGH2} without its error term.}
\label{fig:growth}
\end{figure}

In comparison, the FGH~\cite{FGH} conjecture \eqref{eq:FGH} agrees much better with our champion data (Figure~\ref{fig:growth}).
The conjecture asserts that the main term in the Gaussian model prediction \eqref{eq:gauss} is too large by a factor of $\sqrt{2}$.
It is, moreover, supported by calculations from random matrix theory and a probabilistic model for the primes, as well as by conjectures for the moments of $\zeta$~\cite{CFKRS,KS}.

The champions are consistently smaller than the main term 
of the FGH conjecture. For example, the ratio
\[
\frac{\log|Z(t_n)|}{\sqrt{\log t_n\log\log t_n}}
\]
lies between $0.5889$ and $0.6320$ for $t_n>10^{6}$, rather than near $1/\sqrt{2}=0.7071\ldots$.
This shortfall is of the size predicted by the second term of the expansion~\eqref{eq:FGH2} below, which arises as follows.

The right side of~\eqref{eq:FGH} comes from the bound
\begin{equation}\label{eq:momentbound}
\log M(T)\lesssim(2k)^{-1}\log\bigl(T\,a_k\,G(1+k)^{2}G(1+2k)^{-1}(\log T)^{k^{2}}\bigr)
\end{equation}
suggested by the leading term of the conjectured $2k$-th moment of~\cite{CFKRS,KS}.
Here, $a_k$ is an arithmetic factor~\cite[(5)]{KS} and $G$ is the Barnes $G$-function.
For each sufficiently large $T$, the right side of~\eqref{eq:momentbound} has a local minimum near $k=\sqrt{2\log T/\log\log T}$, and its value there gives the main term in~\eqref{eq:FGH}.
Carrying this asymptotic minimization one term further, using the asymptotic $\log a_k=-k^{2}\log(2e^{\gamma_E}\log k)+o(k^{2})$ of Conrey and Gonek~\cite{ConreyGonek}, predicts
\begin{equation}\label{eq:FGH2}
\log M(T)=\sqrt{\tfrac12\log T\log\log T}\left(1-\frac{\log\log\log T}{2\log\log T}\right)+O\!\left(\sqrt{\frac{\log T}{\log\log T}}\right).
\end{equation}
The correction is the net of $-\tfrac k2\log\log\log T$ from $a_k$ and $+\tfrac k4\log\log\log T$ from the Barnes factor, at the optimal $k$.
At $T=\frontier$ the factor in parentheses is $0.8233$, so~\eqref{eq:FGH2} predicts $0.5822$ for the ratio above, against $0.5894$ for the record at $\frontier$.
It predicts $e^{7.172}\approx1302$ for $M(\frontier)$, against the true value $1423.4498\ldots$, whereas the main term alone predicts about $6070$.
For $t_n>10^{6}$ the values of $\log|Z(t_n)|$ lie between $1.2\%$ and $9.5\%$ above the right side of~\eqref{eq:FGH2} without its error term, and the excess drifts down to $1.9\%$ at $t_{237}$, although not monotonically.

The next term of the expansion~\eqref{eq:FGH2} is $-0.573\sqrt{\log T/\log\log T}$, which is $-1.90$ at $T=\frontier$, and at these heights it is not separated from the terms below it.
Both~\eqref{eq:FGH} and~\eqref{eq:FGH2} are asymptotic: at $T=\frontier$ the bound~\eqref{eq:momentbound} itself, with the exact $a_k$, decreases in $k$ and has no local minimum.
The reason is that the leading term in~\eqref{eq:momentbound} on its own may be far short of the value given by the full moment conjecture when $k$ is large~\cite{HR}.
If all the lower-order terms are included, as in the conjectured inequality~\cite[(30)]{HR}, then the bound does have a minimum at $T=\frontier$.

Another possible explanation for the shortfall is that the champions on our list only come from particularly large gaps between zeros (see Section~\ref{sec:anatomy}). Farmer~\cite[Principle~9.2]{Farmer} conjectures that at sufficiently large heights the champions arise from the ``carrier wave''   
and not from particularly large zero gaps.

\begin{figure}[!ht]
\centering
\includegraphics{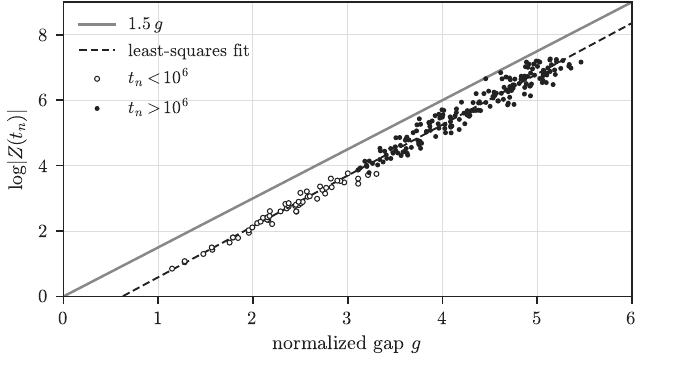}
\caption{The logarithm of the champion values $|Z(t_n)|$ against the 
normalized zero gap $g_n$. The gray line $1.5\,g$ lies just above every champion, so $|Z(t_n)|<e^{1.5\,g_n}$ for all $n\ge2$. The margin is smallest at $n=197$, where it is $0.03$ in $\log|Z|$. The dashed line is the least-squares fit over all $n\ge2$, $\log|Z(t_n)|\approx1.55\,g_n-0.97$. Open circles mark the champions with $t_n<10^{6}$. The first champion lies below the first zero and is left out.}

\label{fig:maxandgap}
\end{figure}

That conjecture arises from two ingredients. The first is a heuristic that the maximum within a large gap is of size $e^{cg}$ for some constant $c$, where $g$ is the normalized zero gap, that is, the length of the gap divided by the mean spacing $2\pi/\log(t/2\pi)$.  In \cite[Section~9.1]{Farmer} the constant is not computed, but a slight elaboration gives $c=\pi/2$.
Figure~\ref{fig:maxandgap} compares that heuristic to our champion data: $\log|Z(t_n)|$ is close to linear in $g_n$, with least-squares slope $1.55$.

The second ingredient is that, based on random matrix models, the largest gaps satisfy $g=O(\sqrt{\log t})$.
More precisely, among $N$ eigenvalues of a random unitary matrix the largest normalized gap is asymptotic to $\sqrt{32\log N}/(2\pi)$~\cite{BenArousBourgade}.
Ben Arous and Bourgade suggest that the largest gap between the zeros up to height $T$ behaves in the same way, with $N$ taken to be the number of these zeros, so that $\log N\sim\log T$.
The two ingredients then suggest that large gaps contribute about $c\sqrt{32\log T}/(2\pi)$ to $\log M(T)$.
This grows more slowly than the main term of~\eqref{eq:FGH}, so at sufficiently large heights the largest values cannot come from large gaps alone, as Farmer argues~\cite[Section~9]{Farmer}.

At our heights the estimate $c\sqrt{32\log T}/(2\pi)$ is too large: with $c=1.55$ it gives $8.92$ at $T=\frontier$, whereas $\log M(\frontier)=7.26$.
Most of the difference comes from the intercept $-0.97$ of the fit in Figure~\ref{fig:maxandgap}, which the estimate ignores, and the rest from the gaps themselves: the largest gap at a champion below $\frontier$ is $5.46$, smaller than $\sqrt{32\log T}/(2\pi)=5.76$.

As a purely empirical description, for the champions with $t_n>10^{3}$, $\log|Z(t_n)|$ differs from $1.31\sqrt{\log t_n}-1.1$ by less than $0.1$.
For the champions with $t_n>10^{6}$, the same holds with $0.55\sqrt{\log t_n\log\log t_n}+0.5$ in place of that expression.
At these heights the data do not favor either form of growth.

\section{Numerical observations about the champions}\label{sec:anatomy}
\begin{figure}[ht]
\centering
\includegraphics{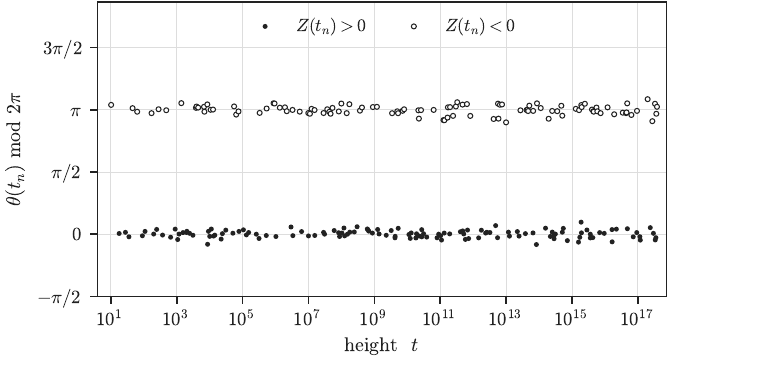}
\caption{The phase $\theta(t_n)$ modulo $2\pi$ at the champions, against $t_n$ (on a logarithmic scale), filled where $Z(t_n)>0$ and open where $Z(t_n)<0$. Each champion lies close to a good Gram point. By a good Gram point we mean a point $t$ where $\theta(t)=k\pi$ for some integer $k$ such that Gram's law $(-1)^kZ(t)>0$ holds \cite[\S6.5]{Edwards}.}
\label{fig:gram}
\end{figure}

At the champions, the values of $\zeta(\half+it)$ cluster near the positive real axis. To quantify this, we use the principal argument
\[
\phi_n= \operatorname{Arg}\zeta(\half+it_n) = \operatorname{Arg}\left(\operatorname{sgn}(Z(t_n))e^{-i\theta(t_n)}\right). 
\]Of the 237 champions in Table~\ref{tab:all}, 232 have
$|\phi_n|<15^\circ$. The median angular distance from the positive real
axis is $3.78^\circ$, and the largest angular distance is $18.15^\circ$.
Equivalently, at the champions, $\theta$ is near an even multiple of $\pi$ when $Z>0$ and near an odd multiple when $Z<0$ (Figure~\ref{fig:gram}).
Or, what amounts to the same, $S(t_n)$ is close to an even integer, since $\phi_n\equiv\pi S(t_n)\pmod{2\pi}$.
Kotnik~\cite[\S4.3]{Kotnik} made a related remark, noting the proximity of $\theta/\pi$ to integers at the increasingly large extrema he found with $t>10^{6}$.

\begin{figure}[ht]
\centering
\makebox[\textwidth][c]{\includegraphics{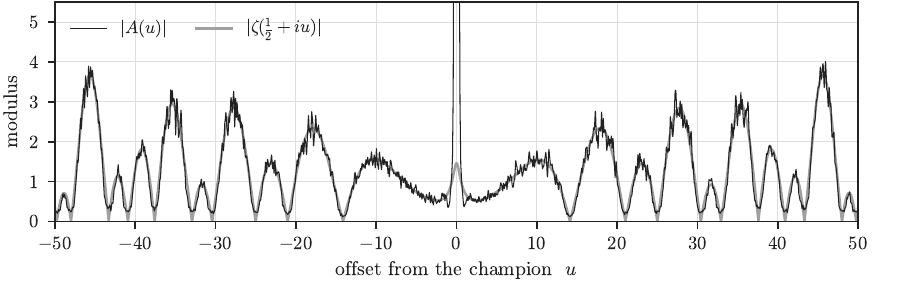}}
\caption{The modulus $|A(u)|$ of the average of $\zeta(\half+i(t_n+u))$ over the champions $t_n$ with $8\le n\le 237$,
against $u$. The gray curve is $|\zeta(\half+iu)|$. The zeros of $\zeta(\half+iu)$ reappear, approximately, as dips of $|A(u)|$. Near $u=0$, $|A(u)|$ leaves the frame, and its central peak has
height $366.96$.}
\label{fig:almostperiod}
\end{figure}

Another interesting numerical phenomenon that we observed, which may be related to the clustering of $\zeta$ near the positive real axis, is that the average of $\zeta(\half+it)$ around the champions resembles $\zeta(\half+it)$ around $t=0$ (see Figure~\ref{fig:almostperiod}).
More precisely, if we define\footnote{The first seven champions have $t_n<100$ and are left out, so that every point
$t_n+u$ that enters the average lies outside the interval $[-50,50]$ in Figure~\ref{fig:almostperiod}.}
\[
A(u):=\frac{1}{230}\sum_{n=8}^{237}\zeta\bigl(\tfrac12+i(t_n+u)\bigr),
\]
then $A(u)\approx\zeta(\half+iu)$ for $1\le|u|\le 50$.
Over this range, the root-mean-square of $|A(u)-\zeta(\half+iu)|$ is $0.15$ times the root-mean-square of $|\zeta(\half+iu)|$, and the arguments of $A(u)$ and $\zeta(\half+iu)$ differ by $5^\circ$ in the median.
The agreement extends beyond $|u|=50$, but it loosens with $|u|$.
Near $u=0$, though, $A(u)$ does not agree with $\zeta(\half+iu)$ at all, since $A(u)$ is large and nearly real and positive, whereas $\zeta(\half)=-1.4603\ldots$.

These numerical phenomena share a common heuristic explanation.
At the champions $t_n$ we found, the numbers $p^{-it_n}$ are close to $1$ for the initial primes (for instance, $p<30$).
For the larger primes up to $y$, where $y=100$, say, the numbers $p^{-it_n}$ are less close to $1$, though still biased toward $1$.
Consequently, the short Euler product
\[
\Pi_y(t):=\prod_{p\le y}\bigl(1-p^{-1/2-it}\bigr)^{-1}
\]
is large at the champions, as one expects if $\Pi_y$ is a good predictor of exceptionally large values of $|\zeta(\half+it)|$.\footnote{In our computations, an exceptionally large $|\Pi_y(t)|$ reliably predicts an exceptionally large peak of $|Z|$. For instance, take $y=100$ and $10^{15}<t<10^{15}+10^{7}$. Of the $54{,}539$ largest peaks of $|\Pi_y(t)|$ in this stretch, which are the top $1\%$ of its peaks, $88\%$ lie between consecutive zeros where the peak of $|Z|$ ranks in the top $1\%$. Conversely, for the $30$ largest peaks of $|Z|$ in the same stretch, the corresponding values of $|\Pi_y(t)|$ are all in the top $1\%$ of its values.}
Indeed, this is the main idea behind the searches for large values in~\cite{BoberHiary,Kotnik,Odlyzko,TKK}, where $y$ ranged from $17$ to about $500$ and the heights from $10^{9}$ to about $3\cdot10^{32}$.

With the initial primes so aligned, their Euler factors are nearly real and positive, and the product $\Pi_y(t_n)$ tends to be as well (when $y\le 100$, say).\footnote{For every $t$, the Euler factor at $p$ lies within an angle $\arcsin(p^{-1/2})$ of the positive real axis. The alignment at the champions goes well beyond this bound. For the champions with $t_n>10^{6}$, the factors at $p=2$, $3$ and $5$ lie within $8.3^\circ$, $6.1^\circ$ and $7.5^\circ$ of the positive real axis in the median, compared with $30^\circ$, $24^\circ$ and $18^\circ$ for a random $t$. The product $\Pi_y(t_n)$ with $y=100$ lies within $11^\circ$, compared with $39^\circ$.}
This would then account for the observed clustering of $\zeta(\half+it_n)$ near the positive real axis, provided $\Pi_y(t_n)$ not only correlates with the size of $\zeta(\half+it_n)$, but also approximates its direction.
Numerically, the direction of $\Pi_y(t_n)$ follows that of $\zeta(\half+it_n)$, but only roughly.

A much better approximation of both the direction and the size of $\zeta(\half+it_n)$ is obtained if, instead of a sharp cutoff, one uses the rescaled smoothed Euler product
\[
\Bigl(\frac{t}{2\pi}\Bigr)^{1/(2\log y)}\widetilde{\Pi}_y(t),
\]
where
\[
\log\widetilde{\Pi}_y(t):=\sum_{2\le m\le y}\Bigl(1-\frac{\log m}{\log y}\Bigr)\frac{\Lam(m)}{m^{1/2+it}\log m}.
\]
For example, if $y=100$ and $t_n>10^{6}$, the ratio of $|\zeta(\half+it_n)|$ to $(t_n/2\pi)^{1/(2\log y)}|\widetilde{\Pi}_y(t_n)|$ lies between $1.09$ and $1.59$, whereas the ratio of $|\zeta(\half+it_n)|$ to $|\Pi_y(t_n)|$ lies between $0.39$ and $3.36$.
Over the same champions, the arguments of $\zeta(\half+it_n)$ and $\widetilde{\Pi}_y(t_n)$ differ by $1.5^\circ$ in the median and by at most $5.7^\circ$, compared with $8.3^\circ$ and $41^\circ$ for $\Pi_y(t_n)$.

Empirically, the argument of $\widetilde{\Pi}_y(t_n)$ is largely controlled by the initial primes $p<30$.
This is not surprising, since the decreasing weights in $\widetilde{\Pi}_y$ amplify the relative contribution of the initial primes.
Indeed, at all the champions we found, for $y=100$ the factors of $\widetilde{\Pi}_y(t_n)$ with $p>30$ together contribute less than $7^\circ$ to its argument.\footnote{Since $\Lam(m)=0$ unless $m$ is a power of a prime, $\widetilde{\Pi}_y(t)$ is a product of factors, one for each prime $p\le y$. The factor at $p$ comes from the terms with $m=p,p^{2},p^{3},\dots$.}
Moreover, because the initial primes are aligned at the champions, the product of the factors with $p<30$ is nearly real and positive.
Specifically, the angular distance of this product from the positive real axis has median $4.9^\circ$ and is at most $22.7^\circ$.
Hence, $\widetilde{\Pi}_y(t_n)$ is nearly real and positive, and hence so is $\zeta(\half+it_n)$.

The marked improvement in the approximation of $\zeta(\half+it_n)$ after rescaling and smoothing $\Pi_y$ can be understood through the explicit formula in \cite[Lemma~1]{SoundMoments}.
We integrate this formula along a horizontal line, as in \cite[p.~986]{SoundMoments}.
Up to an error $O\bigl(\sqrt{y}/(t\log y)^{2}\bigr)$, this gives
\begin{equation}\label{eq:explicit}
\log\zeta(\half+it)=\log\widetilde{\Pi}_y(t)-\frac{1}{\log y}\,\frac{\zeta'}{\zeta}(\half+it)+\frac{1}{\log y}\sum_{\rho}\int_{1/2}^{\infty}\frac{y^{\rho-\sigma-it}}{(\rho-\sigma-it)^{2}}\,d\sigma.
\end{equation}
Since $\zeta(\half+it)=e^{-i\theta(t)}Z(t)$, we have
\begin{equation}\label{eq:logder}
\frac{\zeta'}{\zeta}(\half+it)=-\theta'(t)-i\,\frac{Z'(t)}{Z(t)},\qquad\text{and}\qquad\theta'(t)=\frac12\log\frac{t}{2\pi}+O(t^{-2}).
\end{equation}
So at any peak $\lambda$ of $|Z|$, and in particular at the champions, where $Z'$ vanishes, the term with $\zeta'/\zeta$ is real, and
\[
-\frac{1}{\log y}\,\frac{\zeta'}{\zeta}(\half+i\lambda)=\frac{\log(\lambda/2\pi)}{2\log y}+O(\lambda^{-2}).
\]
The term with $\zeta'/\zeta$ therefore changes the size of the smoothed Euler product but not its direction, and gives rise to the rescaling factor.
It follows that the arguments of $\zeta(\half+i\lambda)$ and $\widetilde{\Pi}_y(\lambda)$ differ by the imaginary part of the contribution of the sum over the zeros in~\eqref{eq:explicit}.
At the champions with $t_n>10^{6}$, this contribution is small, nearly real and positive, and varies little across them.
Hence, at these champions, $\widetilde{\Pi}_y(t_n)$ on its own approximates the direction of $\zeta(\half+it_n)$ well.
At ordinary peaks, by contrast, the contribution of the zeros is large, nearly real and negative.
And its imaginary part, although small compared with its real part, is typically much larger than at the champions.\footnote{For instance, with $y=100$, at the $52{,}045{,}097$ peaks $\lambda$ with $10^{15}<\lambda<10^{15}+10^{7}$, the real part of this contribution has median $-3.08$, and the arguments of $\zeta(\half+i\lambda)$ and $\widetilde{\Pi}_y(\lambda)$ differ by a median of $19.0^\circ$. Among the champions with $t_n>10^{6}$, the two corresponding medians are much smaller in size, $0.34$ and $1.5^\circ$.}
Hence, at these peaks, $\widetilde{\Pi}_y(\lambda)$ approximates the direction of $\zeta(\half+i\lambda)$ much less accurately.

The same phenomenon can be seen through a smoothed sum whose smoothing matches that of $\widetilde{\Pi}_y$ and whose direction is that of ${\zeta(\half+it_n)}$ up to sign.
To see this, note that $Z'(t_n)=0$, since $|Z|$ has a local maximum at $t_n$.
Furthermore, differentiating the Riemann--Siegel formula with two correction terms~\eqref{B:gN}, and using~\eqref{eq:logder} for $\theta'(t)$, we find (see Lemma~\ref{B:lem:Zprime}) that
\begin{equation}\label{eq:Zprime}
Z'(t)=-2\log a\,\Imag\bigl(e^{i\theta(t)}W(t)\bigr)+O\bigl(t^{-3/4}\bigr),
\end{equation}
where $a:=\sqrt{t/(2\pi)}$ and $W$ is the smoothed sum mentioned above, defined by
\[
W(t):=\sum_{m\le a}\Bigl(1-\frac{\log m}{\log a}\Bigr)\,m^{-1/2-it}.
\]
At $t=t_n$, the left side of~\eqref{eq:Zprime} vanishes, so $e^{i\theta(t_n)}W(t_n)$ is real up to a negligible error.
Since $Z(t_n)=e^{i\theta(t_n)}\zeta(\half+it_n)$ is real as well, the directions of $W(t_n)$ and $\zeta(\half+it_n)$ are either equal or opposite, and in fact they are equal at all the champions we found.\footnote{This argument uses only that $Z'(t_n)=0$, so it applies at any peak of $|Z|$, champion or not. The directions of $W(\lambda)$ and $\zeta(\half+i\lambda)$ are equal at $99.6\%$ of the peaks $\lambda$ of $|Z|$ with $10^{15}<\lambda<10^{15}+10^{7}$, and they are opposite at the others, all with $|Z(\lambda)|<11$.}

In turn, the direction of $W(t_n)$ closely follows that of $\widetilde{\Pi}_y(t_n)$, as the matching forms of smoothing suggest and our numerical experiments confirm.
For instance, when $y=100$, ${\operatorname{Arg}W(t_n)\approx 0.8\,\operatorname{Arg}\widetilde{\Pi}_y(t_n)}$ over the champions with $t_n>10^{6}$, with a strong correlation of $0.98$.
Since $\operatorname{Arg}W(t_n)=\operatorname{Arg}\zeta(\half+it_n)$ up to a negligible error, it follows that the imaginary part of the contribution of the zeros in~\eqref{eq:explicit} at these champions, although small, is not random. On average, it is about $-0.2\,\operatorname{Arg}\widetilde{\Pi}_y(t_n)$, though with a weaker correlation of $-0.76$.

The clustering of $\zeta(\half+it_n)$ near the positive real axis explains the height of the central peak in Figure~\ref{fig:almostperiod} around $u=0$, where $A(u)$ does not resemble $\zeta(\half+iu)$.
Because the values $\zeta(\half+it_n)$ point in nearly the same direction, the modulus of their average $A(0)$ should be close to the bound given by the triangle inequality, namely,
\[
\frac{1}{230}\sum_{n=8}^{237}|\zeta(\half+it_n)|=369.5922\ldots.
\]
Indeed, $A(0)=366.95309\ldots+1.4360\ldots i$, and so $|A(0)|=366.95590\ldots$.
The central peak thus reaches $99.29\%$ of this maximal size.
In other words, averaging the complex values $\zeta(\half+it_n)$ loses only $0.71\%$ of their mean modulus through cancellation.

It is natural to ask how much cancellation occurs when we sum over all the maxima $\lambda$ of $|Z(t)|$. On RH, the first moment theorem of Pearce-Crump~\cite[Theorem~2]{PCextrema} gives
\[
\sum_{0<\lambda\leq T}\zeta(\half+i\lambda)
\sim\frac{e^2-3}{4\pi}T\log T,
\]
so the argument of the sum tends to zero.
On RH, $|Z|$ rises from $0$ to $|Z(\lambda)|$ and falls back to $0$ between consecutive distinct zeros, by Lemma~\ref{B:lem:concave}, so $\sum_{0<\lambda\le T}|\zeta(\half+i\lambda)|=\frac12\int_0^T|Z'(t)|\,dt+O(T^{1/6})$. From the work of Curran~\cite[Theorem~1.3]{CurranFreezing} and of Curran and Heycock~\cite[Theorem~1.1]{CurranHeycock}, we may then deduce\footnote{The estimate $\int_0^T|Z'(t)|\,dt\asymp T(\log T)^{5/4}$ holds unconditionally. Since $|Z'(t)|=|\zeta'(\half+it)+\theta'(t)\zeta(\half+it)|$, the upper bound follows from~\cite[Theorem~1.1]{CurranHeycock} with $k=h=\half$ and with $k=\half$, $h=0$. For the lower bound, let $h=C/\log T$ with $C$ large. Since $|a-b|\ge|a|+|b|-2|ab|^{1/2}$, we have $h\int_T^{2T+h}|Z'(u)|\,du\ge\int_T^{2T}|Z(t+h)-Z(t)|\,dt\ge(2c_1-2c_2C^{-1/8})\,T(\log T)^{1/4}$ for large $T$, where $c_1$ comes from the lower bound of~\cite[Theorem~1.3]{CurranFreezing} with $\beta=\frac14$, $h_1=h_2=0$, and $c_2$, which does not depend on $C$, from its upper bound with $\beta=\frac14$, $h_1=0$, $h_2=h$. Choosing $C$ large and dividing by $h$ gives $\int_T^{2T+h}|Z'(u)|\,du\gg T(\log T)^{5/4}$.} that
\[
\sum_{0<\lambda\leq T}|\zeta(\half+i\lambda)|
\asymp T(\log T)^{5/4}.
\]
Consequently,
\[
\frac{\left|\sum_{0<\lambda\leq T}\zeta(\half+i\lambda)\right|}
{\sum_{0<\lambda\leq T}|\zeta(\half+i\lambda)|}
\asymp(\log T)^{-1/4}\to0.
\]
Thus, although the argument of the sum tends to zero, its modulus is a vanishing proportion of the sum of the moduli.\footnote{As an illustration, consider the $52{,}045{,}097$ maxima $\lambda$ with $10^{15}<\lambda<10^{15}+10^{7}$. The average of $\zeta(\half+i\lambda)$ over these maxima is $2.1556-1.3\cdot 10^{-6}i$, which agrees to within $0.2\%$ with the value $2.1592$ given by the first two terms of \cite[Theorem~2]{PCextrema}. By contrast, the average of $|\zeta(\half+i\lambda)|$ is $3.1735$, so averaging loses $32\%$ of the mean modulus through cancellation. Curiously, the sum of $\Imag\zeta(\half+i\lambda)$ is $-69.5$, which is much smaller in size than would be expected if the imaginary parts had independent random signs. Indeed, the root-mean-square of $\Imag\zeta(\half+i\lambda)$ is $3.82$, so with independent signs the sum would typically be of size $3.82\sqrt{52{,}045{,}097}\approx27{,}559$.}
This contrasts with the champions we found, where the same averaging loses very little through cancellation.

With the alignment of the initial primes at the champions, the numbers $m^{-it_n}$ are close to $1$ for $m$ smooth and small, whereas for an integer $m$ with a large prime factor, or for $m$ very large, they vary from one champion to the next.
So, when a Dirichlet polynomial approximating $\zeta(\half+i(t_n+u))$ is averaged over the champions, its terms with $m$ smooth and small ought to average to nearly $m^{-1/2-iu}$, while the other terms should largely cancel.
This would explain the resemblance between $A(u)$ and $\zeta(\half+iu)$ for $u$ away from zero: The averaged Dirichlet polynomial approximating $A(u)$ follows nearly the same initial steps in the complex plane as a Dirichlet polynomial approximating $\zeta(\half+iu)$.

\begin{figure}[ht]
\centering
\makebox[\textwidth][c]{\includegraphics{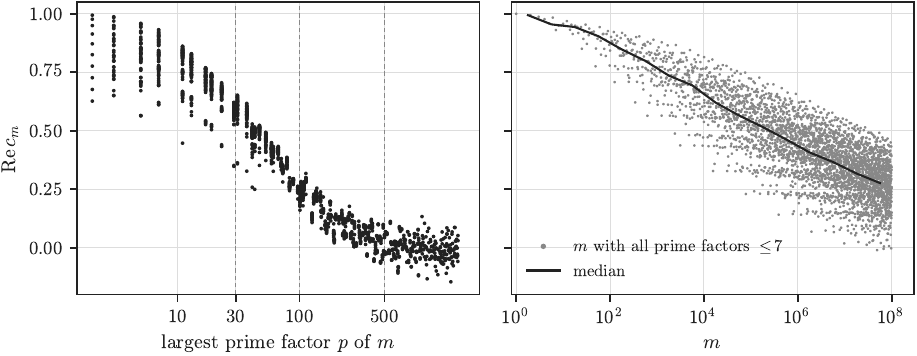}}
\caption{Left: the real part of $c_m$ against the largest prime factor $p$ of $m$ (on a logarithmic scale), for $2\le m\le 2000$, with dashed lines at $p=30$, $100$ and $500$. Right: the real part of $c_m$ against $m$ (on a logarithmic scale), for the integers $m\le 10^8$ whose prime factors are all at most $7$. The black line shows the median of these values over each range $10^{k/2}\le m<10^{(k+1)/2}$. The imaginary part of $c_m$, not shown, satisfies $|\Imag c_m|<0.14$ for all these $m$, no more than the fluctuations of an average of $230$ random unit vectors.}
\label{fig:cm}
\end{figure}

To quantify this phenomenon, define
\[
c_m:=\frac{1}{230}\sum_{n=8}^{237}m^{-it_n}.
\]
The heuristic in the preceding paragraph predicts that $c_m$ is nearly real and close to $1$ for $m$ smooth and small.
For a typical $m$ with a large prime factor, or a typical very large $m$, it predicts that $c_m$ is nearly zero, with a gradual decay in between (see Figure~\ref{fig:cm}).

The real part of $c_m$ depends strongly on the prime factorization of $m$. For example, $\Real c_{29}=0.6143\ldots$, whereas $\Real c_{30}=0.9536\ldots$. Similarly, $\Real c_{61}=0.4101\ldots$, whereas $\Real c_{64}=0.8252\ldots$. In each pair, the two integers are close in size but differ greatly in alignment.
More generally, for $m=p_1\cdots p_k$ where the primes need not be distinct, it is not too hard to prove that
\[
1-k\sum_{j=1}^k(1-\Real c_{p_j})\leq \Real c_m.
\]
Thus, $m$ inherits the alignment of its prime factors, with a loss that grows at most quadratically with $k$.

A further question is whether the prime phases behave approximately independently under averaging over the champions. Independence would imply
\[
c_m\approx\prod_{p^\nu\Vert m}c_{p^\nu}.
\]
To test this approximation, consider the 66 integers $m\leq 1000$ that are $5$-smooth and have at least two distinct prime factors. For these integers, $|c_m|$ lies between $0.69$ and $0.99$, and the distance between the two sides is $2.0\%$ of $|c_m|$ on average, with a maximum of $4.8\%$.
Most of this distance comes from the real parts, whose difference has the same sign for all 66 integers:
\[
\Real c_m >
\Real\left(\prod_{p^\nu\Vert m}c_{p^\nu}\right).
\]
Thus, $m^{-it_n}$ is slightly better aligned than independence predicts, which indicates a dependence among the prime phases.
This excess alignment, however, disappears if the averages $c_m$ are taken over the champions above about $3\cdot10^{10}$ alone. Moreover, it is not specific to the champions.
In our computations at heights from $10^{6}$ to $10^{15}$, excess alignment also occurs for most of these 66 integers if the champions are replaced by the peaks of $|Z|$ at which $\zeta$ is nearly real and positive, regardless of their size.\footnote{This may be because requiring $\zeta(\half+it)$ to be nearly real and positive places an extra constraint on the prime phases, of the form $\sum_{p\le y}p^{-1/2}\sin(t\log p)\approx 0$. Under such a constraint, the phases of different primes tend to offset one another, and the phase of $m^{-it}$ thus stays closer to $0$ than independence would predict.}

Lastly, the zeros of $Z$ next to the champions we found are much farther apart than usual.
For $n\ge 2$, let $\gamma_n^-<t_n<\gamma_n^+$ be the zeros of $Z$ immediately below and above $t_n$.
For the $181$ champions with $t_n>10^{6}$, the ratio of the gap $\gamma_n^+-\gamma_n^-$ to the average gap $2\pi/\log(t_n/(2\pi))$ satisfies
\[
3.10<\frac{\gamma_n^+-\gamma_n^-}{2\pi/\log(t_n/(2\pi))}<5.47.
\]
Typically, $\gamma_n^+-\gamma_n^-$ is about $4.3$ times the average gap, and the ratio tends to increase with $t_n$.
The ratio is better described as a function of the record itself: it is close to $0.63\log|Z(t_n)|+0.69$, with correlation $0.99$ over all champions with $n\ge2$.
In contrast, the two adjacent gaps, below $\gamma_n^-$ and above $\gamma_n^+$, are each smaller than average in $98\%$ of the cases, and both are smaller in $96\%$, with a median of about half the average gap.
So it is as if the zeros next to a champion were pushed away from it, toward their other neighbors.

Odlyzko~\cite{Odlyzko} and Bober and Hiary~\cite{BoberHiary} also observed numerically that large values of $|Z|$ come with wide gaps between the zeros enclosing them, and similarly described the neighboring zeros as pushed aside.
Odlyzko~\cite[\S2.9]{Odlyzko} expected the observed correlation between large values and wide gaps to diminish at large heights.
And Farmer~\cite{Farmer} argues that, at much greater heights, the largest values of $|Z|$ are due not to a wide gap but to a lower density of zeros over a span of many gaps.

The alignment of the initial primes, discussed above, may also help explain this lower density of zeros around the champions.
On RH, the logarithmic derivatives of the Hadamard and Euler products, together with Stirling's approximation, give
\[
\sum_\gamma\frac{1}{1+(t-\gamma)^2}=\frac12\log\frac{t}{2\pi}-\sum_{m\ge2}\frac{\Lambda(m)}{m^{3/2}}\cos(t\log m)+O(t^{-1}).
\]
Here $\gamma$ runs over the ordinates of the nontrivial zeros, counted with multiplicity.
Averaging over the champions with $8\le n\le237$ replaces $\cos(t\log m)$ by $\Real c_m$.
Thus, the positive values of $\Real c_m$ for the initial primes and prime powers contribute toward reducing the weighted count of zeros near the champions.

\section{The champions below $\frontier$}\label{sec:table}
Table~\ref{tab:all} lists the $237$ champions of Theorem~\ref{thm:main}.

{\footnotesize
\begin{longtable}{@{}rlrl@{}}
\caption{The zeta champions below $\frontier$: $t_n$ rounded to three significant digits, and $t_n$ and $Z(t_n)$
to $25$ significant digits, truncated.}\label{tab:all}\\
\toprule
$n$ & $t_n\approx$ & $t_n$ & $Z(t_n)$\\
\midrule
\endfirsthead
\toprule
$n$ & $t_n\approx$ & $t_n$ & $Z(t_n)$\\
\midrule
\endhead
\bottomrule
\endfoot
\input{champions_table.tex}
\end{longtable}
}

\section*{Acknowledgments}
We thank the American Institute of Mathematics for hosting the workshop ``AI and number theory'' (May 27--30, 2026), and the National Science Foundation for its support of the workshop.
This project began at that workshop.
We also thank Anthropic, which provided the workshop participants with a three-month Claude Max subscription.
We thank the College of Arts and Sciences at The Ohio State University for providing the computing resources for these computations, in particular the Unity cluster.
Part of this research was done while G.H. was visiting the University of Jordan during Fall 2026, and G.H. thanks the University of Jordan for its hospitality. APC thanks the Heilbronn Institute for Mathematical Research for its support.

\section*{Statement on the use of AI}
The computer programs were written, and the rounding errors analyzed, with an AI assistant, Claude (Anthropic), in interactive sessions under our direction.
We supplied the problem, the algorithms and the standard of certification, and we reviewed the work systematically at each stage.
The assistant also helped us draft and edit the text of the paper.

\appendix

\section{The sharpened inequality}\label{app:T4p}
\input{appendix_A.tex}

\section{The two-point bound}\label{app:twopoint}
\input{appendix_B.tex}

\section{Implementation}\label{app:impl}
\input{appendix_C.tex}

\section{An independent check to $t=10^{14}$}\label{app:check}
\input{appendix_D.tex}

\section{The number of records in the Gaussian model}\label{app:records}
\input{appendix_E.tex}

\end{document}

%% file: champions_table.tex
1 & $1.02\cdot 10^{1}$ & 10.212\,074\,845\,235\,794\,431\,107\,37 & $-$1.552\,472\,117\,370\,579\,025\,963\,985\\
2 & $1.79\cdot 10^{1}$ & 17.882\,582\,076\,936\,682\,719\,183\,56 & +2.340\,551\,029\,908\,818\,082\,785\,540\\
3 & $2.77\cdot 10^{1}$ & 27.735\,883\,290\,710\,042\,036\,114\,26 & +2.847\,472\,689\,122\,847\,767\,161\,286\\
4 & $3.54\cdot 10^{1}$ & 35.392\,730\,107\,066\,152\,333\,146\,85 & +2.942\,394\,356\,172\,653\,791\,012\,628\\
5 & $4.56\cdot 10^{1}$ & 45.636\,113\,076\,223\,114\,199\,005\,25 & $-$3.664\,836\,803\,185\,087\,095\,482\,802\\
6 & $6.31\cdot 10^{1}$ & 63.060\,427\,707\,720\,625\,313\,390\,74 & $-$4.166\,936\,406\,773\,499\,503\,190\,833\\
7 & $9.07\cdot 10^{1}$ & 90.723\,857\,168\,422\,083\,187\,991\,31 & +4.477\,140\,628\,780\,008\,261\,904\,409\\
8 & $1.09\cdot 10^{2}$ & 108.986\,790\,880\,293\,648\,714\,494\,7 & +5.193\,289\,800\,756\,337\,974\,990\,837\\
9 & $1.72\cdot 10^{2}$ & 171.759\,105\,997\,298\,073\,218\,726\,6 & $-$5.980\,169\,398\,241\,091\,863\,314\,206\\
10 & $2.00\cdot 10^{2}$ & 199.651\,794\,422\,804\,340\,524\,044\,3 & +6.062\,599\,617\,176\,937\,994\,258\,403\\
11 & $2.46\cdot 10^{2}$ & 245.532\,580\,091\,544\,500\,744\,083\,2 & +6.069\,233\,093\,398\,698\,032\,385\,952\\
12 & $2.81\cdot 10^{2}$ & 280.810\,364\,361\,381\,079\,847\,670\,3 & $-$7.003\,472\,476\,436\,154\,541\,852\,718\\
13 & $3.72\cdot 10^{2}$ & 371.545\,465\,593\,410\,926\,544\,753\,8 & +7.570\,230\,349\,954\,784\,672\,961\,389\\
14 & $4.80\cdot 10^{2}$ & 480.401\,432\,210\,827\,988\,886\,323\,1 & $-$8.249\,773\,667\,571\,715\,843\,538\,601\\
15 & $6.52\cdot 10^{2}$ & 652.212\,123\,062\,624\,657\,220\,220\,4 & +9.157\,546\,935\,195\,043\,229\,910\,660\\
16 & $8.98\cdot 10^{2}$ & 897.836\,382\,951\,209\,839\,673\,087\,5 & +9.406\,495\,188\,082\,195\,249\,483\,716\\
17 & $1.07\cdot 10^{3}$ & 1\,069.360\,642\,549\,407\,267\,150\,489 & +9.850\,822\,731\,447\,131\,272\,517\,030\\
18 & $1.18\cdot 10^{3}$ & 1\,178.449\,084\,105\,738\,669\,364\,793 & +10.355\,108\,353\,683\,911\,327\,952\,12\\
19 & $1.38\cdot 10^{3}$ & 1\,378.316\,536\,431\,325\,843\,632\,011 & $-$10.468\,420\,409\,218\,685\,403\,747\,48\\
20 & $1.55\cdot 10^{3}$ & 1\,550.029\,927\,814\,903\,565\,542\,320 & +11.076\,998\,433\,430\,683\,447\,508\,04\\
21 & $1.97\cdot 10^{3}$ & 1\,967.268\,237\,523\,271\,350\,556\,072 & +11.270\,976\,615\,755\,174\,042\,568\,46\\
22 & $2.03\cdot 10^{3}$ & 2\,030.520\,469\,054\,250\,417\,286\,408 & +11.730\,462\,959\,531\,930\,837\,806\,99\\
23 & $2.45\cdot 10^{3}$ & 2\,447.635\,779\,947\,995\,511\,752\,540 & +13.370\,691\,182\,343\,316\,429\,373\,80\\
24 & $3.10\cdot 10^{3}$ & 3\,099.906\,367\,579\,707\,497\,911\,843 & +13.478\,611\,191\,147\,092\,102\,423\,86\\
25 & $3.83\cdot 10^{3}$ & 3\,825.816\,853\,367\,208\,235\,326\,373 & $-$13.496\,680\,904\,126\,385\,796\,426\,34\\
26 & $4.00\cdot 10^{3}$ & 3\,997.707\,223\,692\,711\,980\,133\,751 & $-$13.574\,576\,462\,726\,065\,301\,895\,49\\
27 & $4.48\cdot 10^{3}$ & 4\,478.096\,605\,097\,989\,562\,545\,667 & $-$14.755\,116\,335\,289\,382\,935\,450\,73\\
28 & $6.73\cdot 10^{3}$ & 6\,726.121\,509\,699\,679\,178\,595\,070 & $-$15.611\,866\,397\,150\,622\,200\,668\,43\\
29 & $6.93\cdot 10^{3}$ & 6\,925.621\,938\,102\,553\,969\,079\,542 & $-$15.954\,671\,139\,961\,735\,627\,419\,30\\
30 & $8.48\cdot 10^{3}$ & 8\,475.812\,323\,361\,394\,733\,367\,808 & $-$16.251\,732\,910\,081\,817\,807\,591\,41\\
31 & $8.65\cdot 10^{3}$ & 8\,647.210\,887\,771\,079\,958\,218\,888 & +16.390\,602\,620\,383\,591\,241\,717\,58\\
32 & $9.17\cdot 10^{3}$ & 9\,173.716\,528\,113\,656\,638\,887\,700 & +16.505\,739\,502\,047\,113\,851\,891\,84\\
33 & $1.00\cdot 10^{4}$ & 10\,025.578\,052\,801\,044\,509\,161\,75 & +16.906\,153\,277\,694\,026\,677\,801\,01\\
34 & $1.07\cdot 10^{4}$ & 10\,677.929\,306\,721\,934\,717\,086\,01 & $-$17.236\,586\,472\,504\,817\,147\,136\,28\\
35 & $1.12\cdot 10^{4}$ & 11\,204.207\,757\,792\,148\,495\,458\,65 & +17.336\,727\,390\,371\,427\,001\,387\,02\\
36 & $1.26\cdot 10^{4}$ & 12\,645.135\,236\,060\,072\,099\,084\,39 & $-$18.006\,435\,755\,198\,333\,584\,610\,69\\
37 & $1.31\cdot 10^{4}$ & 13\,125.470\,241\,820\,951\,492\,300\,89 & +18.090\,980\,552\,185\,641\,142\,416\,47\\
38 & $1.43\cdot 10^{4}$ & 14\,303.975\,890\,187\,748\,777\,820\,15 & +19.816\,743\,210\,116\,241\,392\,571\,01\\
39 & $2.23\cdot 10^{4}$ & 22\,299.074\,876\,575\,456\,583\,147\,82 & +21.058\,587\,224\,685\,910\,473\,250\,90\\
40 & $2.43\cdot 10^{4}$ & 24\,329.633\,860\,783\,238\,372\,878\,32 & +21.433\,588\,434\,621\,459\,659\,273\,90\\
41 & $3.08\cdot 10^{4}$ & 30\,774.966\,418\,948\,993\,554\,969\,61 & +23.228\,113\,122\,316\,468\,120\,504\,82\\
42 & $5.06\cdot 10^{4}$ & 50\,626.478\,382\,722\,636\,228\,076\,77 & +23.746\,698\,736\,580\,803\,121\,470\,83\\
43 & $5.51\cdot 10^{4}$ & 55\,104.583\,438\,969\,333\,589\,561\,88 & $-$24.830\,013\,738\,965\,786\,831\,507\,93\\
44 & $6.38\cdot 10^{4}$ & 63\,751.863\,161\,583\,119\,434\,981\,93 & $-$26.073\,238\,465\,968\,012\,531\,720\,93\\
45 & $7.50\cdot 10^{4}$ & 74\,956.025\,038\,183\,615\,870\,397\,32 & $-$27.694\,073\,560\,046\,709\,218\,152\,36\\
46 & $7.74\cdot 10^{4}$ & 77\,403.722\,066\,672\,088\,668\,710\,43 & +28.216\,187\,949\,080\,394\,050\,378\,38\\
47 & $1.06\cdot 10^{5}$ & 105\,731.032\,300\,679\,146\,538\,482\,8 & +28.852\,596\,913\,349\,393\,040\,755\,61\\
48 & $1.30\cdot 10^{5}$ & 130\,060.556\,256\,435\,419\,501\,022\,7 & +31.415\,214\,141\,246\,335\,070\,496\,74\\
49 & $1.52\cdot 10^{5}$ & 152\,359.757\,336\,364\,230\,985\,091\,1 & +32.670\,632\,503\,153\,905\,572\,200\,11\\
50 & $2.61\cdot 10^{5}$ & 260\,538.282\,723\,554\,792\,464\,324\,1 & +34.161\,113\,226\,538\,618\,787\,353\,03\\
51 & $3.14\cdot 10^{5}$ & 314\,464.228\,642\,589\,008\,691\,822\,8 & +34.515\,849\,147\,957\,599\,005\,572\,93\\
52 & $3.29\cdot 10^{5}$ & 328\,768.228\,899\,490\,926\,240\,873\,4 & $-$36.688\,973\,212\,464\,463\,234\,131\,12\\
53 & $5.22\cdot 10^{5}$ & 521\,928.541\,866\,506\,669\,412\,222\,0 & +36.738\,892\,998\,511\,046\,191\,526\,03\\
54 & $5.35\cdot 10^{5}$ & 534\,573.688\,200\,426\,757\,709\,805\,7 & $-$40.990\,914\,886\,711\,310\,576\,230\,08\\
55 & $8.66\cdot 10^{5}$ & 865\,898.755\,361\,794\,848\,461\,042\,1 & $-$42.391\,637\,247\,960\,641\,020\,248\,08\\
56 & $9.30\cdot 10^{5}$ & 929\,650.688\,268\,955\,284\,692\,175\,1 & $-$43.107\,100\,304\,482\,788\,092\,127\,75\\
57 & $1.02\cdot 10^{6}$ & 1\,024\,177.378\,755\,558\,849\,795\,305 & +44.062\,736\,014\,937\,966\,443\,621\,77\\
58 & $1.35\cdot 10^{6}$ & 1\,345\,367.802\,772\,127\,188\,896\,921 & $-$47.592\,776\,140\,639\,607\,671\,292\,71\\
59 & $1.92\cdot 10^{6}$ & 1\,923\,053.135\,018\,874\,658\,365\,465 & $-$48.350\,128\,927\,115\,973\,502\,100\,39\\
60 & $2.19\cdot 10^{6}$ & 2\,186\,410.518\,906\,845\,796\,050\,648 & $-$50.879\,393\,919\,783\,617\,081\,465\,73\\
61 & $2.94\cdot 10^{6}$ & 2\,939\,652.714\,358\,331\,599\,553\,408 & +53.232\,715\,418\,896\,824\,093\,026\,66\\
62 & $3.27\cdot 10^{6}$ & 3\,268\,420.883\,435\,341\,770\,616\,273 & $-$55.204\,088\,035\,736\,745\,787\,997\,62\\
63 & $3.35\cdot 10^{6}$ & 3\,345\,824.546\,021\,425\,683\,249\,275 & +55.767\,275\,828\,268\,471\,753\,337\,88\\
64 & $5.42\cdot 10^{6}$ & 5\,419\,578.489\,301\,983\,356\,905\,464 & $-$58.424\,516\,152\,914\,331\,409\,523\,75\\
65 & $6.16\cdot 10^{6}$ & 6\,155\,416.653\,707\,034\,897\,706\,371 & +61.037\,794\,162\,683\,074\,840\,019\,23\\
66 & $9.85\cdot 10^{6}$ & 9\,850\,232.528\,073\,910\,666\,329\,795 & $-$62.447\,997\,175\,383\,106\,492\,240\,98\\
67 & $9.97\cdot 10^{6}$ & 9\,969\,615.203\,760\,714\,173\,346\,995 & +62.793\,157\,511\,473\,096\,572\,738\,13\\
68 & $1.10\cdot 10^{7}$ & 11\,026\,769.624\,984\,446\,248\,498\,82 & $-$65.674\,460\,508\,790\,690\,864\,252\,36\\
69 & $1.24\cdot 10^{7}$ & 12\,372\,137.487\,611\,898\,965\,439\,11 & $-$67.952\,404\,938\,206\,062\,843\,425\,83\\
70 & $1.52\cdot 10^{7}$ & 15\,236\,834.026\,567\,487\,673\,715\,09 & $-$68.115\,536\,388\,453\,719\,190\,568\,46\\
71 & $1.55\cdot 10^{7}$ & 15\,457\,423.712\,974\,650\,584\,718\,97 & +74.268\,303\,134\,722\,265\,836\,925\,56\\
72 & $2.86\cdot 10^{7}$ & 28\,642\,802.916\,415\,134\,763\,033\,45 & $-$75.213\,161\,030\,016\,550\,566\,404\,72\\
73 & $2.87\cdot 10^{7}$ & 28\,660\,206.960\,841\,668\,313\,778\,23 & +75.624\,534\,274\,007\,098\,752\,027\,07\\
74 & $3.07\cdot 10^{7}$ & 30\,694\,257.761\,605\,750\,662\,549\,98 & +79.679\,012\,000\,197\,459\,300\,423\,40\\
75 & $3.70\cdot 10^{7}$ & 37\,002\,034.097\,305\,883\,419\,428\,76 & $-$80.034\,574\,940\,033\,677\,707\,002\,14\\
76 & $4.28\cdot 10^{7}$ & 42\,792\,359.891\,726\,756\,966\,982\,71 & $-$80.513\,007\,131\,497\,177\,378\,248\,48\\
77 & $4.67\cdot 10^{7}$ & 46\,747\,714.116\,054\,461\,543\,912\,07 & $-$82.469\,451\,415\,033\,712\,656\,486\,45\\
78 & $5.33\cdot 10^{7}$ & 53\,325\,356.508\,449\,086\,389\,835\,69 & $-$84.320\,985\,792\,145\,812\,701\,678\,86\\
79 & $6.01\cdot 10^{7}$ & 60\,090\,302.842\,436\,455\,207\,280\,55 & +84.714\,511\,108\,852\,045\,290\,432\,78\\
80 & $8.18\cdot 10^{7}$ & 81\,792\,403.155\,462\,388\,650\,419\,65 & +85.760\,981\,177\,736\,972\,603\,990\,97\\
81 & $8.30\cdot 10^{7}$ & 82\,985\,411.177\,785\,887\,192\,107\,86 & $-$86.254\,080\,205\,300\,323\,824\,064\,83\\
82 & $8.76\cdot 10^{7}$ & 87\,568\,424.951\,599\,934\,800\,936\,65 & +91.882\,149\,242\,769\,509\,237\,624\,85\\
83 & $9.93\cdot 10^{7}$ & 99\,273\,480.761\,352\,295\,901\,033\,41 & $-$91.988\,564\,547\,122\,793\,412\,632\,13\\
84 & $1.03\cdot 10^{8}$ & 102\,805\,259.027\,572\,759\,846\,861\,3 & +92.642\,613\,617\,210\,066\,256\,151\,56\\
85 & $1.19\cdot 10^{8}$ & 119\,015\,924.891\,140\,993\,892\,209\,4 & +92.653\,513\,154\,054\,248\,446\,446\,92\\
86 & $1.25\cdot 10^{8}$ & 124\,570\,459.059\,570\,915\,789\,226\,5 & +95.157\,917\,397\,465\,876\,849\,697\,58\\
87 & $1.44\cdot 10^{8}$ & 144\,327\,207.118\,139\,835\,359\,432\,4 & $-$95.326\,203\,680\,576\,523\,445\,085\,59\\
88 & $1.52\cdot 10^{8}$ & 151\,614\,082.016\,804\,610\,185\,849\,2 & +97.031\,278\,506\,830\,843\,617\,695\,60\\
89 & $1.74\cdot 10^{8}$ & 173\,723\,252.257\,959\,160\,785\,610\,5 & $-$101.319\,109\,302\,425\,045\,971\,958\,5\\
90 & $1.79\cdot 10^{8}$ & 178\,900\,422.227\,382\,184\,902\,061\,9 & +103.905\,781\,474\,121\,331\,667\,453\,1\\
91 & $2.45\cdot 10^{8}$ & 244\,946\,055.644\,912\,705\,403\,319\,2 & +108.010\,899\,918\,901\,253\,074\,488\,9\\
92 & $2.98\cdot 10^{8}$ & 298\,271\,412.198\,157\,372\,733\,906\,7 & +108.186\,963\,024\,867\,872\,902\,793\,6\\
93 & $3.64\cdot 10^{8}$ & 363\,991\,205.176\,445\,632\,146\,930\,7 & $-$114.450\,946\,994\,146\,439\,158\,308\,9\\
94 & $4.19\cdot 10^{8}$ & 418\,878\,041.160\,035\,509\,628\,866\,2 & $-$118.152\,657\,883\,591\,078\,707\,286\,9\\
95 & $6.08\cdot 10^{8}$ & 607\,838\,127.431\,024\,186\,199\,579\,8 & +118.447\,460\,609\,304\,738\,715\,560\,4\\
96 & $6.31\cdot 10^{8}$ & 631\,240\,860.404\,036\,717\,741\,099\,9 & +119.781\,776\,007\,351\,419\,721\,510\,7\\
97 & $6.73\cdot 10^{8}$ & 673\,297\,382.192\,689\,117\,984\,582\,6 & +124.042\,804\,154\,108\,593\,547\,680\,0\\
98 & $8.69\cdot 10^{8}$ & 868\,556\,070.995\,986\,633\,604\,889\,6 & +128.016\,780\,505\,130\,368\,737\,632\,8\\
99 & $9.00\cdot 10^{8}$ & 900\,138\,526.590\,237\,150\,479\,459\,0 & $-$128.992\,891\,346\,261\,350\,589\,314\,7\\
100 & $1.19\cdot 10^{9}$ & 1\,189\,754\,916.313\,213\,934\,567\,966 & $-$130.487\,833\,623\,266\,255\,625\,578\,7\\
101 & $1.25\cdot 10^{9}$ & 1\,253\,191\,043.688\,387\,233\,473\,033 & +133.119\,553\,189\,960\,576\,442\,572\,9\\
102 & $1.39\cdot 10^{9}$ & 1\,387\,123\,309.986\,046\,490\,799\,085 & +148.727\,892\,902\,918\,482\,872\,349\,5\\
103 & $2.29\cdot 10^{9}$ & 2\,287\,261\,836.552\,279\,171\,559\,398 & +149.403\,502\,185\,653\,810\,003\,437\,3\\
104 & $3.24\cdot 10^{9}$ & 3\,238\,682\,014.814\,002\,316\,888\,792 & +149.611\,196\,090\,101\,243\,801\,093\,1\\
105 & $3.44\cdot 10^{9}$ & 3\,443\,895\,116.936\,687\,282\,522\,499 & $-$152.488\,309\,417\,943\,154\,623\,216\,9\\
106 & $4.21\cdot 10^{9}$ & 4\,209\,002\,696.394\,993\,797\,449\,466 & +155.270\,481\,552\,150\,779\,741\,323\,2\\
107 & $4.27\cdot 10^{9}$ & 4\,266\,153\,346.590\,520\,967\,149\,955 & +157.986\,324\,701\,950\,768\,754\,174\,0\\
108 & $4.95\cdot 10^{9}$ & 4\,945\,603\,697.701\,400\,679\,038\,315 & $-$160.578\,247\,520\,550\,171\,078\,950\,2\\
109 & $5.23\cdot 10^{9}$ & 5\,230\,260\,126.511\,544\,959\,263\,835 & $-$164.581\,323\,612\,888\,846\,164\,815\,8\\
110 & $5.27\cdot 10^{9}$ & 5\,272\,517\,912.850\,525\,611\,611\,107 & +170.198\,917\,086\,884\,068\,413\,108\,1\\
111 & $7.18\cdot 10^{9}$ & 7\,181\,324\,522.907\,909\,466\,704\,314 & $-$171.457\,569\,103\,115\,617\,802\,490\,0\\
112 & $7.97\cdot 10^{9}$ & 7\,965\,404\,181.305\,703\,669\,892\,754 & $-$176.842\,187\,476\,827\,127\,595\,535\,6\\
113 & $1.12\cdot 10^{10}$ & 11\,166\,740\,191.846\,171\,960\,185\,81 & +180.226\,731\,689\,389\,014\,222\,512\,7\\
114 & $1.23\cdot 10^{10}$ & 12\,251\,628\,740.237\,935\,015\,967\,18 & +181.883\,786\,128\,918\,017\,399\,690\,9\\
115 & $1.31\cdot 10^{10}$ & 13\,066\,290\,725.695\,174\,855\,697\,51 & +183.529\,511\,597\,107\,373\,623\,267\,8\\
116 & $1.82\cdot 10^{10}$ & 18\,168\,214\,001.673\,349\,949\,111\,45 & +190.186\,990\,109\,729\,357\,672\,272\,5\\
117 & $1.90\cdot 10^{10}$ & 19\,018\,488\,753.002\,784\,265\,739\,64 & +192.635\,080\,590\,083\,061\,305\,378\,2\\
118 & $2.16\cdot 10^{10}$ & 21\,559\,062\,801.941\,668\,486\,030\,02 & $-$192.996\,370\,881\,992\,455\,928\,144\,4\\
119 & $2.24\cdot 10^{10}$ & 22\,412\,382\,038.812\,786\,338\,273\,41 & $-$196.058\,950\,709\,180\,339\,159\,235\,5\\
120 & $2.32\cdot 10^{10}$ & 23\,165\,396\,411.338\,069\,883\,826\,46 & +196.476\,715\,302\,521\,258\,163\,829\,3\\
121 & $2.60\cdot 10^{10}$ & 25\,985\,505\,104.438\,565\,179\,136\,37 & $-$197.606\,399\,948\,069\,877\,202\,231\,8\\
122 & $2.73\cdot 10^{10}$ & 27\,279\,224\,693.810\,313\,754\,976\,63 & +204.462\,443\,349\,582\,198\,546\,491\,0\\
123 & $2.73\cdot 10^{10}$ & 27\,331\,684\,151.577\,735\,090\,373\,34 & +209.054\,075\,464\,619\,271\,322\,555\,3\\
124 & $3.11\cdot 10^{10}$ & 31\,051\,083\,602.364\,182\,365\,084\,85 & +213.898\,150\,560\,419\,583\,877\,243\,3\\
125 & $3.87\cdot 10^{10}$ & 38\,688\,523\,992.011\,831\,216\,307\,50 & +224.262\,707\,958\,928\,868\,943\,833\,9\\
126 & $6.28\cdot 10^{10}$ & 62\,792\,807\,608.657\,779\,331\,504\,39 & $-$228.391\,679\,624\,847\,795\,709\,583\,9\\
127 & $7.99\cdot 10^{10}$ & 79\,881\,740\,253.040\,388\,538\,869\,78 & +233.330\,090\,858\,782\,642\,212\,528\,1\\
128 & $8.92\cdot 10^{10}$ & 89\,204\,001\,631.349\,852\,001\,998\,04 & +233.648\,098\,265\,249\,800\,908\,847\,8\\
129 & $1.02\cdot 10^{11}$ & 102\,108\,905\,446.095\,546\,568\,143\,3 & +240.103\,122\,968\,681\,929\,945\,349\,3\\
130 & $1.09\cdot 10^{11}$ & 108\,903\,432\,915.370\,253\,795\,684\,2 & +242.415\,418\,739\,267\,173\,644\,294\,2\\
131 & $1.25\cdot 10^{11}$ & 124\,855\,728\,535.680\,009\,692\,877\,7 & $-$246.885\,159\,263\,324\,957\,805\,664\,0\\
132 & $1.31\cdot 10^{11}$ & 131\,443\,859\,639.685\,071\,931\,036\,2 & +251.266\,626\,331\,052\,888\,334\,538\,1\\
133 & $1.33\cdot 10^{11}$ & 133\,159\,989\,048.388\,545\,710\,177\,9 & $-$251.575\,882\,659\,946\,013\,499\,083\,2\\
134 & $1.66\cdot 10^{11}$ & 165\,822\,762\,086.732\,367\,485\,306\,6 & $-$254.192\,365\,522\,998\,258\,369\,517\,2\\
135 & $1.70\cdot 10^{11}$ & 170\,165\,889\,140.424\,799\,651\,544\,9 & $-$256.095\,430\,385\,082\,826\,266\,433\,3\\
136 & $1.93\cdot 10^{11}$ & 192\,604\,855\,973.407\,448\,313\,632\,4 & +258.353\,522\,189\,115\,232\,467\,348\,3\\
137 & $1.98\cdot 10^{11}$ & 197\,804\,421\,842.227\,818\,328\,372\,5 & $-$262.701\,706\,658\,759\,258\,660\,788\,1\\
138 & $2.44\cdot 10^{11}$ & 243\,860\,776\,768.360\,133\,036\,325\,7 & $-$271.337\,625\,074\,484\,507\,810\,997\,9\\
139 & $2.97\cdot 10^{11}$ & 297\,280\,771\,283.496\,679\,446\,743\,1 & $-$276.661\,414\,419\,672\,456\,322\,015\,2\\
140 & $3.26\cdot 10^{11}$ & 326\,473\,979\,757.428\,187\,921\,014\,9 & $-$289.781\,376\,185\,072\,392\,190\,080\,0\\
141 & $4.08\cdot 10^{11}$ & 407\,962\,590\,750.320\,846\,165\,546\,9 & +293.401\,441\,216\,827\,712\,246\,931\,7\\
142 & $4.73\cdot 10^{11}$ & 472\,692\,195\,365.796\,729\,606\,844\,5 & $-$293.832\,870\,254\,699\,266\,703\,666\,9\\
143 & $4.79\cdot 10^{11}$ & 479\,489\,261\,691.339\,254\,205\,093\,6 & +293.844\,687\,886\,594\,450\,834\,327\,7\\
144 & $5.14\cdot 10^{11}$ & 514\,119\,669\,706.650\,652\,734\,895\,1 & +295.025\,789\,487\,333\,445\,313\,085\,2\\
145 & $5.77\cdot 10^{11}$ & 576\,555\,893\,019.852\,818\,287\,726\,6 & +295.374\,884\,737\,025\,192\,185\,017\,5\\
146 & $6.43\cdot 10^{11}$ & 643\,049\,954\,739.247\,191\,739\,087\,8 & $-$297.567\,433\,452\,507\,921\,005\,218\,3\\
147 & $6.70\cdot 10^{11}$ & 669\,980\,906\,189.791\,284\,765\,121\,6 & +301.087\,819\,772\,153\,174\,880\,072\,8\\
148 & $7.23\cdot 10^{11}$ & 722\,931\,694\,992.231\,827\,809\,826\,7 & +309.299\,095\,966\,832\,750\,784\,496\,8\\
149 & $8.13\cdot 10^{11}$ & 812\,980\,259\,631.147\,353\,010\,931\,7 & $-$334.400\,595\,255\,890\,105\,969\,304\,5\\
150 & $1.46\cdot 10^{12}$ & 1\,459\,387\,308\,608.408\,273\,685\,582 & +349.778\,819\,933\,455\,997\,356\,736\,9\\
151 & $1.77\cdot 10^{12}$ & 1\,765\,497\,206\,246.212\,276\,678\,727 & +354.786\,629\,558\,612\,915\,257\,535\,1\\
152 & $2.38\cdot 10^{12}$ & 2\,381\,374\,874\,120.457\,201\,130\,131 & +368.108\,654\,270\,264\,325\,013\,941\,8\\
153 & $2.59\cdot 10^{12}$ & 2\,589\,877\,332\,690.841\,810\,379\,000 & +370.395\,378\,308\,704\,231\,429\,448\,8\\
154 & $3.21\cdot 10^{12}$ & 3\,210\,707\,929\,490.468\,400\,711\,654 & +375.249\,724\,479\,079\,398\,022\,463\,2\\
155 & $4.15\cdot 10^{12}$ & 4\,154\,422\,573\,264.686\,996\,670\,509 & $-$376.392\,782\,999\,696\,344\,226\,740\,8\\
156 & $4.78\cdot 10^{12}$ & 4\,778\,933\,265\,685.642\,358\,945\,826 & +379.550\,315\,920\,291\,418\,203\,643\,8\\
157 & $5.47\cdot 10^{12}$ & 5\,470\,378\,738\,022.840\,021\,662\,265 & +384.588\,062\,248\,378\,873\,277\,378\,9\\
158 & $5.64\cdot 10^{12}$ & 5\,644\,710\,513\,626.782\,668\,523\,733 & $-$393.825\,623\,577\,262\,320\,000\,742\,8\\
159 & $5.83\cdot 10^{12}$ & 5\,831\,344\,113\,614.334\,455\,325\,330 & $-$394.977\,510\,971\,061\,334\,308\,824\,7\\
160 & $6.46\cdot 10^{12}$ & 6\,458\,552\,615\,009.183\,673\,772\,060 & $-$414.528\,718\,094\,401\,411\,047\,158\,8\\
161 & $7.47\cdot 10^{12}$ & 7\,466\,630\,414\,566.976\,220\,683\,407 & $-$432.199\,301\,153\,734\,645\,428\,811\,0\\
162 & $9.92\cdot 10^{12}$ & 9\,918\,400\,224\,732.229\,613\,437\,008 & $-$441.106\,081\,106\,563\,025\,630\,561\,8\\
163 & $1.17\cdot 10^{13}$ & 11\,689\,156\,552\,576.458\,927\,945\,11 & +452.236\,045\,463\,054\,568\,703\,548\,1\\
164 & $1.26\cdot 10^{13}$ & 12\,562\,619\,819\,966.820\,657\,999\,85 & +461.383\,195\,837\,517\,019\,304\,895\,0\\
165 & $2.18\cdot 10^{13}$ & 21\,814\,959\,348\,735.866\,310\,829\,06 & +465.226\,589\,997\,589\,188\,860\,156\,5\\
166 & $2.46\cdot 10^{13}$ & 24\,587\,884\,039\,695.321\,227\,394\,07 & +487.007\,669\,837\,071\,057\,884\,700\,0\\
167 & $2.71\cdot 10^{13}$ & 27\,070\,203\,555\,136.547\,539\,607\,99 & $-$493.545\,110\,302\,017\,383\,779\,836\,4\\
168 & $3.83\cdot 10^{13}$ & 38\,286\,796\,850\,360.603\,091\,623\,57 & +493.790\,663\,436\,943\,744\,480\,161\,3\\
169 & $4.14\cdot 10^{13}$ & 41\,418\,868\,789\,657.444\,906\,069\,84 & $-$498.245\,635\,040\,255\,345\,335\,736\,6\\
170 & $4.50\cdot 10^{13}$ & 45\,038\,593\,401\,277.066\,006\,746\,67 & $-$499.384\,308\,088\,868\,308\,294\,384\,6\\
171 & $4.64\cdot 10^{13}$ & 46\,366\,701\,949\,250.566\,677\,889\,84 & $-$515.600\,847\,380\,573\,888\,281\,463\,7\\
172 & $5.04\cdot 10^{13}$ & 50\,367\,151\,391\,322.863\,322\,235\,42 & $-$522.416\,200\,228\,404\,404\,860\,381\,1\\
173 & $6.51\cdot 10^{13}$ & 65\,124\,691\,804\,661.777\,518\,512\,93 & +532.899\,839\,106\,181\,795\,095\,393\,4\\
174 & $6.58\cdot 10^{13}$ & 65\,791\,367\,379\,393.038\,741\,427\,81 & $-$543.798\,652\,931\,727\,526\,036\,910\,5\\
175 & $8.26\cdot 10^{13}$ & 82\,582\,650\,387\,768.900\,282\,817\,46 & +547.661\,708\,874\,668\,500\,596\,547\,6\\
176 & $8.61\cdot 10^{13}$ & 86\,087\,778\,561\,794.097\,912\,475\,54 & $-$571.600\,961\,631\,789\,116\,000\,254\,1\\
177 & $1.12\cdot 10^{14}$ & 111\,859\,624\,805\,509.272\,858\,595\,1 & $-$583.582\,736\,555\,667\,147\,025\,176\,5\\
178 & $1.56\cdot 10^{14}$ & 156\,235\,364\,098\,107.694\,294\,174\,7 & +596.170\,747\,498\,144\,020\,563\,352\,8\\
179 & $1.95\cdot 10^{14}$ & 194\,692\,022\,665\,489.954\,698\,499\,1 & $-$598.540\,470\,621\,298\,744\,957\,999\,0\\
180 & $2.20\cdot 10^{14}$ & 219\,641\,976\,774\,869.189\,083\,648\,7 & +611.827\,893\,082\,877\,127\,254\,429\,7\\
181 & $2.49\cdot 10^{14}$ & 249\,209\,250\,849\,789.489\,328\,066\,0 & $-$621.996\,476\,866\,814\,569\,205\,135\,6\\
182 & $2.50\cdot 10^{14}$ & 250\,405\,979\,323\,242.119\,748\,584\,5 & +624.749\,883\,605\,964\,998\,026\,565\,2\\
183 & $2.84\cdot 10^{14}$ & 283\,961\,186\,174\,374.677\,240\,781\,4 & +640.674\,183\,374\,760\,170\,596\,430\,0\\
184 & $2.85\cdot 10^{14}$ & 285\,182\,164\,681\,422.501\,819\,917\,4 & +645.597\,081\,729\,569\,543\,822\,120\,4\\
185 & $3.10\cdot 10^{14}$ & 310\,249\,750\,693\,767.931\,646\,445\,7 & +650.664\,896\,684\,936\,390\,132\,243\,8\\
186 & $3.55\cdot 10^{14}$ & 354\,511\,107\,257\,610.773\,588\,109\,7 & $-$662.892\,846\,853\,046\,840\,611\,433\,5\\
187 & $4.71\cdot 10^{14}$ & 471\,427\,420\,181\,121.604\,308\,963\,7 & $-$668.712\,071\,018\,658\,883\,385\,094\,4\\
188 & $5.04\cdot 10^{14}$ & 504\,091\,600\,534\,970.689\,529\,533\,2 & $-$672.138\,026\,952\,242\,050\,852\,738\,7\\
189 & $5.06\cdot 10^{14}$ & 506\,044\,483\,208\,373.894\,721\,010\,4 & +691.882\,564\,211\,717\,862\,561\,688\,1\\
190 & $5.42\cdot 10^{14}$ & 541\,654\,335\,948\,321.995\,602\,078\,6 & +692.143\,262\,120\,006\,524\,722\,002\,5\\
191 & $7.19\cdot 10^{14}$ & 719\,342\,003\,522\,637.674\,274\,068\,5 & +738.756\,025\,279\,705\,766\,083\,225\,0\\
192 & $1.29\cdot 10^{15}$ & 1\,294\,470\,344\,924\,966.910\,034\,218 & $-$755.199\,782\,978\,768\,140\,245\,043\,5\\
193 & $1.57\cdot 10^{15}$ & 1\,565\,323\,954\,034\,647.071\,155\,675 & +765.399\,817\,790\,622\,790\,143\,923\,2\\
194 & $1.63\cdot 10^{15}$ & 1\,628\,272\,927\,158\,262.519\,152\,828 & $-$769.571\,296\,438\,520\,509\,059\,314\,2\\
195 & $1.71\cdot 10^{15}$ & 1\,712\,699\,231\,280\,354.311\,098\,594 & +770.130\,437\,723\,989\,800\,561\,769\,2\\
196 & $1.88\cdot 10^{15}$ & 1\,879\,366\,551\,434\,726.454\,942\,282 & +776.161\,967\,677\,735\,780\,203\,171\,6\\
197 & $1.90\cdot 10^{15}$ & 1\,899\,829\,738\,073\,184.745\,619\,913 & $-$778.175\,441\,573\,362\,239\,064\,555\,3\\
198 & $1.92\cdot 10^{15}$ & 1\,920\,836\,142\,505\,458.416\,318\,816 & +783.069\,077\,646\,732\,419\,102\,518\,8\\
199 & $1.95\cdot 10^{15}$ & 1\,954\,451\,350\,021\,854.513\,458\,890 & $-$797.044\,826\,913\,766\,944\,859\,945\,3\\
200 & $2.44\cdot 10^{15}$ & 2\,442\,419\,294\,160\,211.800\,546\,514 & $-$805.649\,139\,939\,332\,277\,552\,763\,7\\
201 & $2.82\cdot 10^{15}$ & 2\,822\,894\,619\,382\,242.359\,472\,884 & +819.621\,457\,300\,202\,983\,708\,484\,1\\
202 & $3.57\cdot 10^{15}$ & 3\,572\,764\,988\,314\,405.102\,206\,165 & +834.156\,659\,453\,706\,962\,512\,319\,6\\
203 & $3.57\cdot 10^{15}$ & 3\,574\,936\,896\,063\,745.646\,176\,693 & +839.253\,247\,028\,903\,230\,355\,454\,1\\
204 & $4.02\cdot 10^{15}$ & 4\,019\,807\,338\,298\,923.751\,700\,289 & $-$843.740\,125\,838\,230\,422\,546\,694\,5\\
205 & $4.26\cdot 10^{15}$ & 4\,257\,232\,978\,148\,261.797\,668\,956 & +855.363\,506\,775\,649\,847\,461\,213\,1\\
206 & $4.41\cdot 10^{15}$ & 4\,407\,742\,278\,640\,922.584\,738\,105 & $-$867.232\,674\,583\,354\,603\,232\,538\,1\\
207 & $4.53\cdot 10^{15}$ & 4\,531\,395\,251\,434\,316.744\,937\,346 & $-$873.610\,287\,823\,468\,050\,233\,256\,2\\
208 & $5.50\cdot 10^{15}$ & 5\,497\,105\,681\,283\,818.453\,510\,781 & $-$885.996\,447\,552\,390\,529\,731\,116\,2\\
209 & $5.82\cdot 10^{15}$ & 5\,820\,848\,266\,184\,705.775\,833\,549 & $-$904.924\,617\,229\,920\,050\,139\,345\,1\\
210 & $6.87\cdot 10^{15}$ & 6\,869\,284\,037\,933\,465.208\,873\,999 & +924.706\,405\,629\,830\,652\,927\,196\,2\\
211 & $7.34\cdot 10^{15}$ & 7\,339\,200\,090\,079\,766.782\,819\,921 & $-$925.753\,432\,380\,568\,422\,688\,855\,7\\
212 & $9.46\cdot 10^{15}$ & 9\,460\,455\,379\,268\,814.253\,183\,763 & +937.198\,524\,264\,630\,175\,715\,453\,8\\
213 & $1.19\cdot 10^{16}$ & 11\,937\,648\,540\,502\,343.968\,065\,06 & $-$970.871\,428\,821\,665\,322\,178\,023\,9\\
214 & $1.63\cdot 10^{16}$ & 16\,281\,430\,044\,440\,615.032\,508\,58 & +1\,006.391\,611\,487\,242\,783\,423\,145\\
215 & $1.65\cdot 10^{16}$ & 16\,451\,604\,678\,742\,887.780\,693\,22 & +1\,016.376\,027\,724\,605\,024\,527\,539\\
216 & $1.90\cdot 10^{16}$ & 18\,979\,363\,794\,866\,095.397\,982\,80 & $-$1\,053.891\,456\,213\,817\,148\,552\,974\\
217 & $2.20\cdot 10^{16}$ & 22\,047\,185\,752\,752\,248.402\,171\,92 & +1\,066.300\,507\,475\,207\,537\,256\,562\\
218 & $3.45\cdot 10^{16}$ & 34\,454\,731\,316\,823\,669.181\,036\,85 & $-$1\,076.680\,443\,198\,269\,673\,415\,889\\
219 & $4.36\cdot 10^{16}$ & 43\,589\,480\,769\,630\,994.715\,045\,72 & $-$1\,082.767\,911\,709\,777\,071\,566\,189\\
220 & $4.50\cdot 10^{16}$ & 44\,971\,579\,222\,519\,143.602\,952\,08 & $-$1\,103.689\,026\,477\,437\,660\,361\,272\\
221 & $4.72\cdot 10^{16}$ & 47\,150\,498\,156\,777\,198.835\,261\,32 & $-$1\,122.707\,885\,020\,778\,907\,602\,624\\
222 & $4.77\cdot 10^{16}$ & 47\,693\,235\,442\,181\,477.614\,416\,36 & +1\,134.162\,455\,173\,863\,786\,349\,961\\
223 & $6.30\cdot 10^{16}$ & 63\,035\,095\,553\,341\,021.152\,923\,32 & $-$1\,141.046\,481\,452\,867\,684\,893\,624\\
224 & $7.19\cdot 10^{16}$ & 71\,873\,364\,572\,864\,435.146\,228\,04 & +1\,194.331\,258\,447\,658\,567\,497\,804\\
225 & $9.18\cdot 10^{16}$ & 91\,848\,770\,475\,067\,744.425\,937\,48 & +1\,202.086\,519\,582\,760\,221\,397\,010\\
226 & $9.33\cdot 10^{16}$ & 93\,305\,879\,017\,455\,074.752\,484\,10 & $-$1\,218.120\,253\,112\,223\,672\,350\,255\\
227 & $1.14\cdot 10^{17}$ & 113\,952\,185\,794\,848\,461.637\,922\,5 & +1\,220.929\,933\,416\,988\,012\,839\,713\\
228 & $1.18\cdot 10^{17}$ & 117\,780\,756\,700\,758\,779.547\,261\,8 & +1\,294.527\,231\,707\,349\,027\,812\,006\\
229 & $1.97\cdot 10^{17}$ & 196\,522\,947\,049\,922\,872.831\,476\,3 & $-$1\,294.718\,915\,915\,190\,456\,223\,337\\
230 & $2.36\cdot 10^{17}$ & 236\,232\,852\,967\,244\,300.631\,045\,8 & +1\,294.831\,713\,965\,720\,110\,542\,578\\
231 & $2.73\cdot 10^{17}$ & 272\,792\,948\,569\,033\,962.230\,522\,9 & $-$1\,300.877\,661\,828\,673\,779\,287\,939\\
232 & $2.94\cdot 10^{17}$ & 294\,286\,805\,006\,786\,023.159\,469\,3 & +1\,320.727\,637\,001\,624\,950\,256\,000\\
233 & $3.29\cdot 10^{17}$ & 328\,760\,724\,778\,553\,340.933\,928\,6 & $-$1\,336.138\,184\,570\,015\,829\,413\,174\\
234 & $3.34\cdot 10^{17}$ & 334\,168\,314\,303\,095\,531.034\,672\,3 & +1\,355.763\,445\,858\,806\,304\,197\,631\\
235 & $3.50\cdot 10^{17}$ & 350\,032\,385\,574\,610\,908.638\,830\,2 & +1\,382.112\,208\,802\,796\,588\,147\,354\\
236 & $3.60\cdot 10^{17}$ & 359\,844\,738\,081\,749\,587.622\,861\,8 & $-$1\,401.109\,329\,259\,622\,294\,396\,586\\
237 & $3.78\cdot 10^{17}$ & 377\,983\,303\,380\,580\,171.368\,732\,6 & $-$1\,423.449\,829\,352\,899\,550\,124\,571\\*

%% file: appendix_A.tex
Theorem~\ref{A:thm:T4p} is the inequality on which the sieve of Appendix~\ref{app:impl} rests. This theorem sharpens \cite[Theorem~4]{Simonic} of Simoni\v{c}, which is an explicit version of the main proposition of Soundararajan \cite[p.~984]{SoundMoments}. Compared with Simoni\v{c}'s theorem, our inequality \eqref{A:T4p} allows for $\log(t/(2\pi))$ in place of $\log t$ and for $2(1+\alpha)/(t\log x)$ in place of $3(1+\alpha)/\log x$. Without these refinements, the search for champions at large heights would be infeasible with the computing resources available to us. For example, near $t=10^{17}$, we estimate that our search would be more than a thousand times slower without the refinements.

Throughout, $\Lam$ is the von Mangoldt function and $\rho$ runs over the nontrivial zeros of $\zeta$, with sums over $\rho$ taken in symmetric pairs. RH is
used in the proof of Theorem~\ref{A:thm:T4p}.

\begin{theorem}\label{A:thm:T4p}
Let $t\ge 10$, $\alpha\ge 0.49123$, and $2\le x\le t^{2}$, with
$\alpha\le\tfrac32\log x$. Set
\[
\sigma_{x,\alpha}:=\frac12+\frac{\alpha}{\log x}.
\]
Then, on RH, for $t$
not coinciding with the ordinate of a zero of $\zeta$,
\begin{equation}\label{A:T4p}
\begin{split}
\log\Bigl|\zeta\Bigl(\tfrac12+it\Bigr)\Bigr| \le{}&
\sum_{2\le m\le x}\frac{\Lam(m)\log(x/m)\cos(t\log m)}{m^{\sigma_{x,\alpha}}\log m\,\log x}
+\frac{1+\alpha}{2}\cdot\frac{\log\frac{t}{2\pi}}{\log x}\\
&+\frac{2(1+\alpha)}{t\log x}
+\frac{e^{-\alpha}}{\sqrt{x}\,\log^{2}x}\Bigl(1+\frac{1}{x(x^{2}-1)}\Bigr).
\end{split}
\end{equation}
\end{theorem}

\begin{remark}
The assumption $\alpha\le\tfrac32\log x$ in Theorem~\ref{A:thm:T4p} gives $\sigma_{x,\alpha}\le 2$.
Simoni\v{c}'s theorem does not state this assumption, but his proof uses it as well when applying \cite[Lemma~1]{Simonic}.
The assumption holds in our computations, where $\alpha=0.49123$ and $x\ge 300$.
\end{remark}

The proof of Theorem~\ref{A:thm:T4p} follows that of \cite[Theorem~4]{Simonic}, with Lemma~\ref{A:lem:L1p} below used in place of the first inequality of \cite[Lemma~1]{Simonic}.
This inequality, which is due to Karatsuba and Korol\"ev \cite[Chapter~II, \S1, Lemma~2]{KK}, bounds the modulus of $\zeta'(s)/\zeta(s)-\sum_{\rho}1/(s-\rho)$, whereas the proof of the theorem requires only an upper bound for the negative of its real part.
Lemma~\ref{A:lem:L1p} bounds this quantity directly, which is the source of the sharper bound in Theorem~\ref{A:thm:T4p}.

\begin{lemma}\label{A:lem:L1p}
Let $s=\sigma+it$ with $0\le\sigma\le 2$ and $t\ge 10$, $s$ not a zero of $\zeta$. Then
\begin{equation}\label{A:L1p}
-\Real\Bigl\{\frac{\zeta'}{\zeta}(s)-\sum_{\rho}\frac{1}{s-\rho}\Bigr\}
\le\frac12\log\frac{t}{2\pi}+\frac{1}{t}.
\end{equation}
\end{lemma}

\begin{proof}
Write
\[
E(s):=\frac{\zeta'}{\zeta}(s)-\sum_{\rho}\frac{1}{s-\rho}.
\]
We want an upper bound for
$-\Real E(s)$.
Let $\psi:=\Gamma'/\Gamma$. By \cite[Corollary~10.14]{MV} (see also \cite[\S12]{Davenport}),
\[
\frac{\zeta'}{\zeta}(s)=-\sum_{\rho}\frac{1}{\rho}+\frac{\log\pi}{2}-\frac{1}{s-1}-\frac12\,\psi\Bigl(\frac s2+1\Bigr)
+\sum_{\rho}\Bigl(\frac{1}{s-\rho}+\frac{1}{\rho}\Bigr).
\]
Therefore,
\begin{equation}\label{A:one}
E(s)=-\frac12\,\psi\Bigl(\frac s2+1\Bigr)+\frac{\log\pi}{2}+\frac{1}{1-s}.
\end{equation}

Put $z:=s/2+1$, so $\Real z=\sigma/2+1\in[1,2]$ and $\Imag z=t/2\ge 5$.
Binet's second formula for the digamma function \cite[\S12.32, Example]{WW}, applicable when $\Real z>0$, reads
\begin{equation}\label{A:binet}
\psi(z)=\log z-\frac{1}{2z}-I(z),\qquad
I(z):=2\int_{0}^{\infty}\frac{u\,du}{(u^{2}+z^{2})(e^{2\pi u}-1)} .
\end{equation}

Combining \eqref{A:one} and \eqref{A:binet}, and taking the negative of
the real part, gives
\begin{equation}\label{A:three}
-\Real E(s)=
\underbrace{\tfrac12\log\tfrac{|z|}{\pi}}_{V_1}
\;\underbrace{-\,\tfrac12\Real\tfrac{1}{2z}}_{V_2}
\;\underbrace{-\,\tfrac12\Real I(z)}_{V_3}
\;\underbrace{-\,\Real\tfrac{1}{1-s}}_{V_4}.
\end{equation}

We bound the four terms in turn.

\medskip
\noindent\emph{Term $V_1$.}
We have
\[
|z|^{2}=\Bigl(\frac\sigma2+1\Bigr)^{2}+\frac{t^{2}}{4}\le\frac{t^{2}}{4}\Bigl(1+\frac{16}{t^{2}}\Bigr).
\]
Since $\log(1+v)\le v$ for nonnegative $v$, we obtain $\log|z|\le\log(t/2)+8/t^{2}$, and hence
\[
V_1\le\frac12\log\frac{t}{2\pi}+\frac{4}{t^{2}}.
\]

\medskip
\noindent\emph{Term $V_2$.}
We have
\[
\Real\frac{1}{2z}=\frac{\sigma/2+1}{2|z|^{2}}>0,
\]
so $V_2<0$ and we can discard it.

\medskip
\noindent\emph{Term $V_3$.}
For every $u\ge 0$,
\[
|u^{2}+z^{2}|\ge\bigl|\Imag(u^{2}+z^{2})\bigr|=2\,\Real z\,\Imag z\ge t,
\]
since $\Real z\ge 1$ and $\Imag z=t/2$. By \cite[Chapter~2, (11.02)]{Olver},
\[
\int_{0}^{\infty}\frac{u\,du}{e^{2\pi u}-1}=\frac{\Gamma(2)\zeta(2)}{(2\pi)^{2}}=\frac{1}{24}.
\]
Therefore, $|I(z)|\le 2\cdot(1/t)\cdot(1/24)=1/(12t)$, and so $V_3\le 1/(24t)$.

\medskip
\noindent\emph{Term $V_4$.}
We have
\[
\Real\frac{1}{1-s}=\frac{1-\sigma}{(1-\sigma)^{2}+t^{2}}
\]
and $|1-\sigma|\le 1$ on $[0,2]$, so $V_4\le 1/t^{2}$.

\medskip
Assembling the bounds for the terms $V_1$, $V_2$, $V_3$ and $V_4$ in \eqref{A:three} gives
\[
-\Real E(s)\le\frac12\log\frac{t}{2\pi}+\frac{4}{t^{2}}+\frac{1}{24t}+\frac{1}{t^{2}}
\le\frac12\log\frac{t}{2\pi}+\frac{1}{t},
\]
since $5/t^{2}+1/(24t)\le 1/t$ for $t\ge 10$.
\end{proof}

\begin{proof}[Sketch of proof of Theorem~\ref{A:thm:T4p}]
We indicate the changes to the proof of \cite[Theorem~4]{Simonic}.
Let $s=\sigma+it$ with $\tfrac12\le\sigma\le\sigma_{x,\alpha}$, and, as in \cite[(20)]{Simonic}, let
\[
F(s):=\sum_{\gamma}\frac{\sigma-\frac12}{(\sigma-\frac12)^{2}+(t-\gamma)^{2}},
\]
where $\gamma$ runs over the ordinates of the nontrivial zeros.
On RH, $F(s)=\Real\sum_{\rho}1/(s-\rho)$.
The condition $\alpha\le\tfrac32\log x$ gives $\sigma_{x,\alpha}\le 2$, so Lemma~\ref{A:lem:L1p} applies and gives, on RH,
\begin{equation}\label{A:33p}
-\Real\frac{\zeta'}{\zeta}(s)\le\frac12\log\frac{t}{2\pi}+\frac1t-F(s).
\end{equation}
This replaces \cite[(33)]{Simonic}, which has $\tfrac12\log t+3$ in place of $\tfrac12\log(t/(2\pi))+1/t$.
Simoni\v{c} uses (33) twice.
Integrated over $\sigma$ from $\tfrac12$ to $\sigma_{x,\alpha}$, it gives \cite[(34)]{Simonic}.
At $\sigma=\sigma_{x,\alpha}$, (33) bounds the term $-\Real(\zeta'/\zeta)(\sigma_{x,\alpha}+it)/\log x$ in \cite[(36)]{Simonic}.
With \eqref{A:33p} in place of (33), these two uses contribute
\[
\frac{\alpha}{\log x}\Bigl(\frac12\log\frac{t}{2\pi}+\frac1t\Bigr)+\frac{1}{\log x}\Bigl(\frac12\log\frac{t}{2\pi}+\frac1t\Bigr)
=\frac{1+\alpha}{2}\cdot\frac{\log\frac{t}{2\pi}}{\log x}+\frac{1+\alpha}{t\log x},
\]
in place of
\[
\frac{1+\alpha}{2}\cdot\frac{\log t}{\log x}+\frac{3(1+\alpha)}{\log x}.
\]
The rest of the proof is unchanged.
In particular, the bounds for the integrals $J_7$ and $J_8$ in \cite[(36)]{Simonic} give the last term of \eqref{A:T4p}.
The bound for $J_9$ and the terms with $F$ from \cite[(34)]{Simonic} and from \eqref{A:33p} at $\sigma=\sigma_{x,\alpha}$ add up to
\[
\frac{F(\sigma_{x,\alpha}+it)}{\log x}\Bigl(\frac{e^{-\alpha}}{\alpha}-\frac{\alpha}{2}-1\Bigr),
\]
which is negative for $\alpha\ge 0.49123$.
This proves \eqref{A:T4p} with $(1+\alpha)/(t\log x)$ in place of ${2(1+\alpha)/(t\log x)}$.
We state Theorem~\ref{A:thm:T4p} with the extra factor $2$ because our computations use this form.
\end{proof}

%% file: appendix_B.tex
Theorem~\ref{A:thm:T4p} bounds $|\zeta(\half+it)|$ at a single point $t$, and the Riemann--Siegel formula gives $Z(t)$ at a single point $t$.
The search needs bounds that hold at every point of an interval.
We obtain them from the following elementary bound, which uses the values at the two endpoints of the interval and a bound for the second derivative.
RH is used in two places in this appendix. The first is Corollary~\ref{B:cor:sieve}, which rests on Theorem~\ref{A:thm:T4p}, and the second is Lemma~\ref{B:lem:concave}.

\begin{lemma}[Two-point bound]\label{B:lem:twopt}
Let $f$ be twice continuously differentiable on $[t_0,t_1]$, let $h:=t_1-t_0$, and let $C\ge 0$.
\begin{enumerate}
\item[(i)] If $f''\ge -C$ on $[t_0,t_1]$, then
$\max_{[t_0,t_1]}f\le\max\bigl(f(t_0),f(t_1)\bigr)+Ch^{2}/8$.
\item[(ii)] If $|f''|\le C$ on $[t_0,t_1]$, then
$\max_{[t_0,t_1]}|f|\le\max\bigl(|f(t_0)|,|f(t_1)|\bigr)+Ch^{2}/8$.
\end{enumerate}
\end{lemma}

\begin{proof}
Let $\ell$ be the linear function with $\ell(t_0)=f(t_0)$ and $\ell(t_1)=f(t_1)$, and let
\[
g(t):=f(t)-\ell(t)-\frac{C}{2}(t-t_0)(t_1-t).
\]
Under the hypothesis of (i), $g''=f''+C\ge 0$, so $g$ is convex on $[t_0,t_1]$.
Since $g(t_0)=g(t_1)=0$, it follows that $g\le 0$ on $[t_0,t_1]$.
Hence, for $t_0\le t\le t_1$,
\[
f(t)\le\ell(t)+\frac{C}{2}(t-t_0)(t_1-t)\le\max\bigl(f(t_0),f(t_1)\bigr)+\frac{Ch^{2}}{8},
\]
because $\ell(t)$ lies between $f(t_0)$ and $f(t_1)$, and $(t-t_0)(t_1-t)\le h^{2}/4$.
This proves (i).
Under the hypothesis of (ii), both $f$ and $-f$ satisfy the hypothesis of (i).
Applying (i) to each of them proves (ii), since $\max\bigl(\pm f(t_0),\pm f(t_1)\bigr)\le\max\bigl(|f(t_0)|,|f(t_1)|\bigr)$.
\end{proof}

We first apply Lemma~\ref{B:lem:twopt}(i) to the sum over $m\le x$ on the right side of \eqref{A:T4p}.
Let $\alpha\ge 0.49123$ and $x\ge 2$ with $\alpha\le\tfrac32\log x$, as in Theorem~\ref{A:thm:T4p}, and let
\[
S_x(t):=\sum_{2\le m\le x}\frac{\Lam(m)\log(x/m)\cos(t\log m)}{m^{\sigma_{x,\alpha}}\log m\,\log x},\qquad
Q(x):=\sum_{m\le x}\frac{\Lam(m)\log(x/m)\log m}{m^{\sigma_{x,\alpha}}\log x} .
\]

\begin{corollary}\label{B:cor:sieve}
Let $t_1>t_0\ge 10$ with $x\le t_0^{2}$, and let $h:=t_1-t_0$.
Then, on RH, for $t_0\le t\le t_1$ not coinciding with the ordinate of a zero of $\zeta$,
\begin{equation}\label{B:sieve}
\begin{split}
\log\Bigl|\zeta\Bigl(\tfrac12+it\Bigr)\Bigr|\le{}&\max\bigl(S_x(t_0),S_x(t_1)\bigr)+\frac{Q(x)\,h^{2}}{8}
+\frac{1+\alpha}{2}\cdot\frac{\log\frac{t_1}{2\pi}}{\log x}\\
&+\frac{2(1+\alpha)}{t_1\log x}
+\frac{e^{-\alpha}}{\sqrt{x}\,\log^{2}x}\Bigl(1+\frac{1}{x(x^{2}-1)}\Bigr).
\end{split}
\end{equation}
\end{corollary}

\begin{proof}
The sum $S_x$ is the first term on the right side of \eqref{A:T4p}, and $S_x''\ge -Q(x)$ because the coefficients of $S_x$ are nonnegative.
Lemma~\ref{B:lem:twopt}(i) therefore gives, for $t_0\le t\le t_1$,
\[
S_x(t)\le\max\bigl(S_x(t_0),S_x(t_1)\bigr)+\frac{Q(x)\,h^{2}}{8}.
\]
On the right side of \eqref{A:T4p}, the sum of the second and third terms increases with $t$, because its derivative is
\[
\frac{1+\alpha}{t\log x}\Bigl(\frac12-\frac2t\Bigr),
\]
which is positive for $t\ge 10$. The fourth term does not depend on $t$.
The claim now follows from Theorem~\ref{A:thm:T4p}.
\end{proof}

We next apply Lemma~\ref{B:lem:twopt}(ii) to the Riemann--Siegel sum with its first two correction terms.
Let $\theta$ and $Z$ be as in Section~\ref{sec:intro}. For $t>0$ let $a:=\sqrt{t/(2\pi)}$, and for an integer $N\ge 1$ let
\begin{equation}\label{B:gN}
Z_N(t):=2\sum_{m\le N}\frac{\cos\bigl(\theta(t)-t\log m\bigr)}{\sqrt m}
+\frac{(-1)^{N-1}}{\sqrt a}\Bigl(C_0(p)+\frac{C_1(p)}{a}\Bigr),
\end{equation}
where $p:=a-N$ and
\[
C_0(p):=\frac{\cos\bigl(2\pi(p^{2}-p-\tfrac1{16})\bigr)}{\cos(2\pi p)},\qquad
C_1(p):=-\frac{C_0'''(p)}{96\pi^{2}} .
\]
At the zeros of $\cos(2\pi p)$, which are also zeros of the numerator, $C_0$ is extended by continuity, so it is an entire function of $p$.

\begin{lemma}\label{B:lem:C0}
For real $p$ with $-\tfrac14\le p\le\tfrac54$ and every integer $k\ge 0$,
\[
\bigl|C_0^{(k)}(p)\bigr|\le k!\,4^{k}\cosh\pi .
\]
\end{lemma}

\begin{proof}[Sketch of proof]
Let $Q$ be the rectangle $-\tfrac12\le\Real p\le\tfrac32$, $|\Imag p|\le\tfrac14$.
On $Q$ the numerator of $C_0$ has modulus at most $\cosh\pi$, since $|\cos w|\le\cosh(\Imag w)$ and $|\Imag 2\pi(p^{2}-p-\tfrac1{16})|=2\pi|\Imag p|\,|2\Real p-1|\le\pi$.
On the boundary of $Q$ we have $|\cos(2\pi p)|\ge 1$, since $|\cos(2\pi p)|^{2}=\cos^{2}(2\pi\Real p)+\sinh^{2}(2\pi\Imag p)$.
By the maximum principle, $|C_0|\le\cosh\pi$ on $Q$.
The disk of radius $\tfrac14$ about $p$ lies in $Q$, so Cauchy's estimate gives the bound.
\end{proof}

Gabcke~\cite[Kap.~IV, \S2, Satz~2(b)]{Gabcke} writes the correction terms in the variable $1-2p$.
In terms of $p$, as in \eqref{B:gN}, his theorem gives
\begin{equation}\label{B:gabcke}
|Z(t)-Z_N(t)|\le\frac{0.053}{t^{5/4}}\qquad\text{for $t\ge 200$ and $N=\lfloor a\rfloor$.}
\end{equation}

\begin{corollary}\label{B:cor:walk}
Let $N\ge 1$ be an integer, let $2\pi N^{2}\le t_0<t_1\le 2\pi(N+1)^{2}$ with $t_0\ge 200$, and let $h:=t_1-t_0$.
Then, for every $C$ such that $|Z_N''|\le C$ on $[t_0,t_1]$,
\[
\max_{[t_0,t_1]}|Z|\le\max\bigl(|Z_N(t_0)|,|Z_N(t_1)|\bigr)+\frac{Ch^{2}}{8}+\frac{0.053}{t_0^{5/4}}.
\]
Moreover, $C=32\sqrt N$ is such a number.
\end{corollary}

\begin{proof}[Sketch of proof]
The displayed bound follows from Lemma~\ref{B:lem:twopt}(ii) applied to $Z_N$, together with~\eqref{B:gabcke}, which, by continuity, also holds at $t=2\pi(N+1)^{2}$ with this $N$.

To bound $Z_N''$, we differentiate \eqref{B:gN} twice with respect to $t$, using $dp/dt=da/dt=1/(4\pi a)$ together with Lemma~\ref{B:lem:C0} to bound the derivatives of $C_0(p)$ and $C_1(p)$ with respect to $t$. This gives
\begin{equation}\label{B:ZNpp}
|Z_N''(t)|\le\sum_{m\le N}\frac{2}{\sqrt m}\bigl(\theta'(t)-\log m\bigr)^{2}
+|\theta''(t)|\sum_{m\le N}\frac{2}{\sqrt m}+\frac{4.3}{a^{5/2}},
\end{equation}
where the last term bounds the contribution of the correction terms.
To see this, write the correction terms in~\eqref{B:gN} as $\pm r(a)$, with $r(a):=a^{-1/2}C_0(a-N)+a^{-3/2}C_1(a-N)$.
By the chain rule, with $da/dt=1/(4\pi a)$, the second derivative of $r(a)$ with respect to $t$ is $(r''(a)-r'(a)/a)/(16\pi^{2}a^{2})$, where $r'$ and $r''$ are derivatives with respect to $a$.
The leading part of this second derivative, $a^{-5/2}C_0''(p)/(16\pi^{2})$, is at most $2.35\,a^{-5/2}$ by Lemma~\ref{B:lem:C0}, and the other parts add at most $1.86\,a^{-5/2}$ for $t\ge 200$, which gives the last term of \eqref{B:ZNpp}.

Now, by the definition of $\theta$ in Section~\ref{sec:intro},
\[
\theta'(t)=\frac12\,\Real\psi(z)-\frac{\log\pi}{2},\qquad
\theta''(t)=-\frac14\,\Imag\psi'(z),\qquad z:=\frac14+\frac{it}{2},
\]
where $\psi$ is the digamma function.
For $z=\tfrac14+it/2$ we have $|u^{2}+z^{2}|=|u+iz|\,|u-iz|$, where $|u+iz|\ge\max\bigl(|u-t/2|,\tfrac14\bigr)$ and $|u-iz|\ge t/2$.
Hence, $|u^{2}+z^{2}|\ge t^{2}/8$ for $0\le u\le t/4$, and $|u^{2}+z^{2}|\ge t/8$ for all $u\ge 0$.
Splitting the integral that defines $I(z)$ in \eqref{A:binet} at $u=t/4$ gives
\[
|I(z)|\le 2\cdot\frac{8}{t^{2}}\cdot\frac{1}{24}+2\cdot\frac{8}{t}\int_{t/4}^{\infty}\frac{u\,du}{e^{2\pi u}-1}\le\frac{2}{3t^{2}}+10^{-100}\qquad\text{for $t\ge 200$}.
\]
Since $a=\sqrt{t/(2\pi)}$, Binet's formula \eqref{A:binet} at this $z$ and this bound for $I(z)$ give $|\theta'(t)-\log a|\le 1/t^{2}$ for $t\ge 200$.
Differentiating \eqref{A:binet} with respect to $z$, and bounding the integral term of $\psi'$ as in the proof of Lemma~\ref{B:lem:concave}, we also get $|\theta''(t)-1/(2t)|\le 2/t^{3}$ for $t\ge 200$.
Since $\theta'(t)-\log m=\log(a/m)+\delta$ with $\delta:=\theta'(t)-\log a$, the first sum in \eqref{B:ZNpp} is
\[
\sum_{m\le N}\frac{2}{\sqrt m}\Bigl(\log\frac{a}{m}+\delta\Bigr)^{2},\qquad |\delta|\le\frac{1}{t^{2}}.
\]
The function $q(u):=2u^{-1/2}\log^{2}(a/u)$ decreases for $1\le u\le a$, so
\[
\sum_{m\le N}\frac{2}{\sqrt m}\log^{2}\frac{a}{m}\le q(1)+\int_1^N q(u)\,du=4\sqrt N\Bigl(\Bigl(\log\frac aN+2\Bigr)^{2}+4\Bigr)-2(\log a+4)^{2},
\]
and similarly $\sum_{m\le N}2/\sqrt m\le 4\sqrt N$. Since $\log(a/N)\le\log(1+1/N)$, the right side of the last display exceeds $32\sqrt N-2(\log a+4)^{2}$ by at most $6.9$ for $N\ge 5$, and the terms with $\delta$ and $\theta''$ and the last term of \eqref{B:ZNpp} add less than $0.1$.
Thus, using that $t\ge 200$, hence $N\ge 5$, we get
\[
|Z_N''(t)|\le 32\sqrt N-2(\log a+4)^{2}+8<32\sqrt N .
\]
\end{proof}

Corollary~\ref{B:cor:walk} does not cover two kinds of intervals, which we treat as follows.
\begin{enumerate}
\item An interval with $t_0<200$.
Let $\gamma_1=14.134725\ldots$ be the first positive zero of $Z$.
For $\gamma_1<t<200$ we apply Lemma~\ref{B:lem:twopt}(ii) to $Z$ itself, rather than to $Z_N$, with the values of $Z$ computed with the arbitrary-precision interval arithmetic library Arb~\cite{Arb}.
We take $C=32\sqrt N$ as in Corollary~\ref{B:cor:walk}, which is valid there because $|Z''|\le 8.38$ for $0\le t\le 200$, by a further computation in Arb.
For $0<t\le\gamma_1$ we verify with interval arithmetic that the first champion, at $t=10.21\ldots$, is the only local maximum of $|Z|$.
\item An interval $[t_0,t_1]$ that contains a point $t^{*}:=2\pi(N+1)^{2}$ in its interior, with $N\ge 1$ an integer.
At $t^{*}$ the function $Z_N$ is replaced by $Z_{N+1}$.
We therefore cut the interval at two points $t^{-}<t^{*}<t^{+}$ with $t^{+}-t^{-}=2^{-40}$.
Corollary~\ref{B:cor:walk} applies to $[t_0,t^{-}]$ with $Z_N$ and to $[t^{+},t_1]$ with $Z_{N+1}$.
On the short interval in between, the mean value theorem and~\eqref{B:gabcke} give
\begin{equation}\label{B:switch}
\max_{[t^{-},t^{+}]}|Z|\le\max\bigl(|Z_N(t^{-})|,|Z_{N+1}(t^{+})|\bigr)+2^{-40}D+\frac{0.053}{(t^{-})^{5/4}},
\end{equation}
where $D:=4\sqrt{N+2}\,\bigl(\log(N+3)+1\bigr)+1$.
Here we used that $|Z_N'|\le D$ on $[t^{-},t^{*}]$ and $|Z_{N+1}'|\le D$ on $[t^{*},t^{+}]$.
Indeed, when~\eqref{B:gN} is differentiated, the sum contributes at most $4\sqrt{N+1}\,\bigl(\log(N+2)+1\bigr)$ in absolute value, since it has at most $N+1$ terms, $a<N+2$ on $[t^{-},t^{+}]$, and $|\theta'(t)-\log a|\le 1/t^{2}$, as in the proof of Corollary~\ref{B:cor:walk}.
The correction terms contribute less than $1$, by Lemma~\ref{B:lem:C0} and $da/dt=dp/dt=1/(4\pi a)$.
\end{enumerate}

Corollary~\ref{B:cor:walk} and the bound~\eqref{B:switch} rule out intervals, but they cannot isolate a champion, because on their own they do not exclude the possibility of several local maxima of $|Z|$ in the same interval.
To exclude this possibility we use the fact that, on RH, $|Z|$ has a unique local maximum between consecutive distinct positive zeros.
Edwards~\cite[\S8.3]{Edwards} proves this for large $t$, but we need it for $t>\gamma_1$.
To this end, we derive the following explicit form of the Edwards formula.

\begin{lemma}\label{B:lem:concave}
Let $\gamma$ run over the ordinates of the nontrivial zeros of $\zeta$, counted with multiplicity, and let
\[
P(t):=\frac{2(t^{2}-\frac14)}{(t^{2}+\frac14)^{2}}+\frac14\,\Real\psi'\Bigl(\frac14+\frac{it}{2}\Bigr).
\]
Then $P(t)<2/t^{2}$ for $t\ge 14$. Moreover, on RH,
\begin{equation}\label{B:logZpp}
(\log|Z|)''(t)=-\sum_{\gamma}\frac{1}{(t-\gamma)^{2}}+P(t)
\end{equation}
for $t>0$ not coinciding with the ordinate of a zero of $\zeta$. Finally, on RH, $\log|Z|$ is strictly concave between any two consecutive positive zeros of $Z$, so $|Z|$ has exactly one local maximum between them.
\end{lemma}

\begin{proof}
On RH, the identity follows by differentiating the formula for $Z'/Z$ in~\cite[\S8.3]{Edwards} term by term, which is valid by \cite[\S4.7, Corollary]{WW} because the series $\sum_{\gamma}(t-\gamma)^{-2}$ converges uniformly on every closed interval that contains no ordinate $\gamma$.
The first term of $P(t)$ is less than $2/t^{2}$.
For the second term, we differentiate Binet's formula \eqref{A:binet} under the integral sign, as in \cite[\S12.32, Example]{WW}.
For $\Real z>0$, this gives
\[
\psi'(z)=\frac1z+\frac{1}{2z^{2}}+4z\int_0^\infty\frac{u\,du}{(u^{2}+z^{2})^{2}(e^{2\pi u}-1)}.
\]
Let $z=\tfrac14+it/2$ with $t\ge 14$. Then
\[
\Real\Bigl(\frac1z+\frac{1}{2z^{2}}\Bigr)=-\frac{t^{2}/16-3/64}{|z|^{4}}.
\]
As in the proof of Corollary~\ref{B:cor:walk}, $|u^{2}+z^{2}|\ge t^{2}/8$ for $0\le u\le t/4$ and $|u^{2}+z^{2}|\ge t/8$ for all $u\ge 0$.
Hence, the modulus of the integral term is at most
\[
4|z|\Bigl(\frac{64}{t^{4}}\int_0^\infty\frac{u\,du}{e^{2\pi u}-1}+\frac{64}{t^{2}}\int_{t/4}^\infty\frac{u\,du}{e^{2\pi u}-1}\Bigr)<\frac{11|z|}{t^{4}},
\]
because the first integral equals $1/24$ and the second is less than $10^{-3}/t^{2}$.
The ratio of $11|z|/t^{4}$ to $(t^{2}/16-3/64)/|z|^{4}$ is less than $0.4$ at $t=14$, and it decreases as $t$ increases.
Therefore, $\Real\psi'(\tfrac14+it/2)<0$ for $t\ge 14$, so the second term of $P(t)$ is negative.
Since the first term is less than $2/t^{2}$, this shows that $P(t)<2/t^{2}$ for $t\ge 14$.

Now let $t>\gamma_1$, where $\gamma_1=14.13\ldots$ is the smallest positive ordinate.
Assume that $t$ does not coincide with an ordinate.
The sum over $\gamma$ in~\eqref{B:logZpp} contains the terms with $\gamma=\gamma_1$ and $\gamma=-\gamma_1$, all its terms are nonnegative, and $u\mapsto u^{-2}$ is strictly convex for $u>0$.
Hence,
\[
\sum_{\gamma}\frac{1}{(t-\gamma)^{2}}\ge\frac{1}{(t-\gamma_1)^{2}}+\frac{1}{(t+\gamma_1)^{2}}>\frac{2}{t^{2}}>P(t).
\]
So, by~\eqref{B:logZpp}, $(\log|Z|)''<0$ at every such $t$, and $\log|Z|$ is strictly concave between any two consecutive positive zeros of $Z$.
\end{proof}

Accordingly, when an interval may contain a champion, we proceed to locate the zeros of $Z$ in and around the interval.
Between two consecutive distinct zeros it then suffices to locate the local maximum of $|Z|$, which is the largest value of $|Z|$ between these two zeros.
That no zero has been missed is certified by Turing's method \cite{Turing}, in the corrected form given by Lehman \cite[Theorem~1]{Lehman}, applicable for $t>168\pi$.
For the champions that lie below $168\pi$, we apply Turing's method once at $t=585.27\ldots$, which counts all the zeros from $0$.

Finally, we justify the differentiation of the Riemann--Siegel formula that leads to~\eqref{eq:Zprime}.

\begin{lemma}\label{B:lem:Zprime}
For $t\ge 200$, let $a:=\sqrt{t/(2\pi)}$ and
\[
W(t):=\sum_{m\le a}\Bigl(1-\frac{\log m}{\log a}\Bigr)\,m^{-1/2-it}.
\]
Then
\[
Z'(t)=-2\log a\,\Imag\bigl(e^{i\theta(t)}W(t)\bigr)+O\bigl(t^{-3/4}\bigr),
\]
where the implied constant is absolute.
\end{lemma}

\begin{proof}[Sketch of proof]
Let $N\ge 1$ be an integer, and let $J$ be the set of $t\ge 200$ with $2\pi N^{2}\le t\le 2\pi(N+1)^{2}$.
On $J$ we write $Z=Y+H$, where
\[
Y(t):=Z_N(t)+\frac{(-1)^{N-1}}{\sqrt a}\sum_{k=2}^{4}\frac{C_k(p)}{a^{k}}
\]
and $C_2$, $C_3$, $C_4$ are the next three coefficients of the Riemann--Siegel formula.
Like $C_1$, they are finite linear combinations of derivatives of $C_0$ \cite[Kap.~III, \S1]{Gabcke}.
By Gabcke~\cite[Kap.~IV, \S2, Satz~2(b)]{Gabcke}, $|H(t)|<0.017\,t^{-11/4}$ on $J$, where the right end of $J$ is included by continuity.

By Taylor's theorem,
\[
|H'(t)|\le\frac{2}{|h|}\max_J|H|+\frac{|h|}{2}\max_J|H''|
\]
whenever $t$ and $t+h$ lie in $J$.
Here $H''=Z''-Y''$, and $Y''=O(t^{1/4})$ as in the proof of Corollary~\ref{B:cor:walk}.
Moreover, $Z$ extends to an analytic function on the disk of radius $\tfrac14$ about $t$, on which its factor $\zeta$ is $O(t^{3/4}\log t)$ \cite[Corollary~1.17]{MV} and its factor $e^{i\theta}$ has modulus $O(t^{1/8})$, by Stirling's formula.
Cauchy's estimate then gives $Z''(t)=O(t^{7/8}\log t)$.
Since the points of $J$ differ by a factor of at most $2$, it follows that $\max_J|H''|=O(t^{7/8}\log t)$.
Taking $|h|=t^{-29/16}$, with the sign of $h$ chosen so that $t+h$ lies in $J$, we get $H'(t)=O(t^{-15/16}\log t)$.

It remains to differentiate $Y$.
On $J$ the sum that defines $W$ runs over $m\le N$, since the term with $m=N+1$ appears only at the right end of $J$, where its coefficient is $0$.
Since $|\theta'(t)-\log a|\le 1/t^{2}$, as in the proof of Corollary~\ref{B:cor:walk}, the derivative of the sum in~\eqref{B:gN} is therefore $-2\log a\,\Imag\bigl(e^{i\theta(t)}W(t)\bigr)+O(t^{-7/4})$.
The derivative of the correction terms is $O(t^{-3/4})$, by Lemma~\ref{B:lem:C0} and $da/dt=dp/dt=1/(4\pi a)$.
\end{proof}

%% file: appendix_C.tex
This appendix describes how the bounds of Appendices~\ref{app:T4p} and~\ref{app:twopoint} are applied, and the software and hardware that we used.

\subsection*{The search}
For $200\le t<10^{6}$ we apply Corollary~\ref{B:cor:walk}, with $C=32\sqrt N$, on a grid that covers this range with spacing $\tfrac18$.
An interval that is not ruled out is treated as described in Appendix~\ref{app:twopoint}, after Lemma~\ref{B:lem:concave}.
The intervals that Corollary~\ref{B:cor:walk} does not cover are treated as described in Appendix~\ref{app:twopoint}.

For $t\ge 10^{6}$ we work in segments of length at most $10^{12}$, in two steps.
In the first step, which we call the sieve, we discard intervals with Corollary~\ref{B:cor:sieve}, taking $\alpha=0.49123$.
The sieve has four stages. They use $x=300$ with $h=\tfrac12$, then $x=300$ with $h=\tfrac18$, then $x=1000$ with $h=\tfrac18$, and finally $x=10^{4}$ with $h=\tfrac1{32}$.
Each stage is applied only to the intervals that the stage before it has kept.
An interval is discarded only if the right side of \eqref{B:sieve} is less than the logarithm of the largest value of $|Z|$ found so far below the segment.

In the second step we examine the intervals that remain.
We compute $Z_N$ on a grid of spacing $\tfrac1{16}$ and apply Corollary~\ref{B:cor:walk}. For $C$, we take the term-by-term bound~\eqref{B:ZNpp} from the proof of the corollary, evaluated at the right end of the segment, where that bound is largest.
A subinterval that is not ruled out is examined on finer grids, of spacing down to $\tfrac1{256}$.
A subinterval that is still not ruled out is treated as described in Appendix~\ref{app:twopoint}, after Lemma~\ref{B:lem:concave}.

Corollaries~\ref{B:cor:sieve} and~\ref{B:cor:walk}, together with~\eqref{B:switch}, bound $|Z(t)|$ at every point of each discarded interval, and the search covers $t<5.77\cdot10^{17}$, which exceeds $\frontier$.
So the search also certifies $\max_{0\le t<\frontier}|Z(t)|=|Z(t_{237})|$, including between the last zero of $Z$ below $\frontier$ and $\frontier$ itself.

As an example of how the search proceeds, consider the $10{,}000$ segments of length $10^{12}$ in the range $10^{17}\le t<1.1\cdot 10^{17}$.
The numbers that follow are averages over these segments.

A segment contains $2\cdot 10^{12}$ intervals of length $\tfrac12$.
The first stage of the sieve, with $x=300$ and $h=\tfrac12$, discards about $99\%$ of them and keeps about $2.3\cdot 10^{10}$.
Each interval that is kept is divided into four subintervals of length $\tfrac18$, and it is discarded at a later stage only if all four are ruled out.
The second stage, with $x=300$ and $h=\tfrac18$, keeps about $2.1\cdot 10^{8}$ of these intervals.
The third stage, with $x=1000$ and $h=\tfrac18$, keeps about $4.2\cdot 10^{4}$ of them.
Kept intervals that are at most $1$ apart are then joined, which leaves about $3.2\cdot 10^{4}$ intervals.
The fourth stage, with $x=10^{4}$ and $h=\tfrac1{32}$, keeps between two and three of them.

The intervals that the sieve keeps are then examined with Corollary~\ref{B:cor:walk}, and with~\eqref{B:switch} if they contain a point $2\pi(N+1)^{2}$ in their interior.
In our example, every one of them is ruled out, so the range $10^{17}\le t<1.1\cdot 10^{17}$ contains no champion.

\subsection*{Allowances for rounding errors}
We compute all quantities with explicit allowances for rounding errors, and we add these allowances to the right sides of the bounds.
Each allowance is a worst-case bound whenever the behavior of the computer arithmetic is documented, or derived mathematically from published source code, or tested on every input.
This is the case everywhere except in the summation of the terms of $S_{300}$ in the first stage of the sieve ($x=300$, $h=\tfrac12$).
We perform this summation on NVIDIA graphics processing units (GPUs), which round the factors to the reduced-precision format TensorFloat-32 and accumulate the products in single precision.
There is no official documentation of how this accumulation rounds, and it may vary with the hardware and the software.
We therefore determined the rounding rules by direct testing, for the GPUs and the software that we used.
These rules imply that the worst-case error of the summation of the terms of $S_{300}$ in the first stage of the sieve is less than $2.3\cdot 10^{-5}$, which is well within the $1.9\cdot 10^{-3}$ that our allowance of $8\cdot 10^{-3}$ for this stage reserves for this error.
The rest of the allowance covers the error from rounding the factors to TensorFloat-32.

\subsection*{Certified digits and software}
The values of $t_n$ and $Z(t_n)$ in Table~\ref{tab:all} are certified with interval arithmetic in Arb, at a precision of at least $320$ bits.
For each champion we obtain an interval that contains $t_n$ and an interval that contains $Z(t_n)$.
Both intervals are narrow enough to determine the $25$ digits displayed.
In Turing's method we evaluate the integrals of $\theta$ in closed form, with an explicit bound for the remainder in Binet's second formula for $\log\Gamma$ \cite[\S12.32]{WW}, and we accept a sign of $Z$ only where $|Z|$ exceeds a bound for the error of its computed value.
In the first stage of the sieve, we carry out the summation of the terms of $S_{300}$ as a matrix product on the GPU, with the linear algebra library cuBLAS.

\subsection*{Hardware and running time}
We ran the search on the Unity cluster of the Ohio State University, on nodes with H200 GPUs, and most of the later checks on a laptop computer.
A job uses one GPU and up to $128$ central processing unit (CPU) cores.
The first three stages of the sieve run on the GPU, and the remaining steps run on the CPU cores.
For $10^{12}\le t<5.77\cdot 10^{17}$, a range that contains $\frontier$, the sieve took about $2{,}700$ GPU-hours in total.
The time per segment of length $10^{12}$ increases from about $15$ seconds near $t=10^{16}$ to about $20$ seconds near $t=5.7\cdot 10^{17}$.
The increase occurs because the term with $\log(t_1/(2\pi))$ in \eqref{B:sieve} grows with $t_1$ faster than the logarithm of the record, so that the sieve discards a smaller share of the intervals.

%% file: appendix_D.tex
One of the authors (A.~S.) computed the champions through the $186$th champion by a
different GPU method.
This was done independently of the sieve of Appendix~\ref{app:impl}, and before that
sieve had reached this height.
Write $a=\sqrt{t/(2\pi)}$.
We work on the closed pieces $[2\pi N^{2},2\pi(N+1)^{2}]$ for $N\ge5$, with the piece for $N=5$ split at $t=200$.
On a piece, $N$ denotes its index and $p:=a-N\in[0,1]$.
The method is based on the Riemann--Siegel main sum
\[
F(t)=\sum_{n\le N}n^{-1/2}e^{it\log n}.
\]
The sum over $m\le N$ in \eqref{B:gN}, including its factor $2$, equals
$2\,\Real\bigl(e^{i\theta(t)}\overline{F(t)}\bigr)$.
By \eqref{B:gN} and \eqref{B:gabcke},
\[
Z(t)=2\,\Real\bigl(e^{i\theta(t)}\overline{F(t)}\bigr)+E(t),
\qquad
|E(t)|\le\eta(t):=\frac{1}{\sqrt a}+\frac{4.7}{a^{3/2}}+\frac{0.053}{t^{5/4}}
\]
for $t\ge200$.
At the right endpoint of a piece, where $\lfloor a\rfloor=N+1$, \eqref{B:gabcke} still holds with this $N$ by continuity.
In $\eta$ we used $|C_0(p)|\le 1$ for $0\le p\le1$, as we show at the end of this appendix.
By Lemma~\ref{B:lem:C0} with $k=3$, we also have
$|C_1(p)|\le 3!\,4^{3}\cosh\pi/(96\pi^{2})=4\cosh\pi/\pi^{2}<4.7$.
Hence
\[
|Z(t)|\le 2|F(t)|+\eta(t).
\]
Each term of $\eta(t)$ decreases as $t$ increases.

On a piece with a given $N$, let $N_1=\lfloor\sqrt N\rfloor$ and write
\[
F(t)=F_1(t)+F_2(t)+N^{-1/2}e^{it\log N},
\]
where $F_1$ is the sum over $n<N_1$ and $F_2$ is the sum over $N_1\le n<N$.
Here $F_1$ and $F_2$ denote these fixed exponential polynomials, also at points
outside the piece.
The last term has modulus $N^{-1/2}$.
The frequencies of $F_1$ lie in $[0,\log N_1)$, and those of $F_2$ lie in
$[\log N_1,\log N)$.
Let $\widehat F_1:=F_1$ and $\widehat F_2(t):=e^{-i\omega t}F_2(t)$, where $\omega$ is the center of the band of $F_2$.
We interpolate each $\widehat F_j$ from its values on a regular oversampled grid by a
truncated Gaussian-regularized cardinal series~\cite{Odlyzko,Qian}.
Since $|\widehat F_j|=|F_j|$, this shift does not change the modulus.

As in the sieve, almost every interval is discarded without a dense
evaluation of $Z$.
For $j=1,2$, let $\mathcal I_j$ be the interpolation operator, with truncated kernel $K_j$
and grid points $s_k$.
Its Lebesgue constant is
\[
\Lambda_j:=\sup_{t}\sum_k|K_j(t-s_k)|.
\]
This is the norm of $\mathcal I_j$ from the maximum norm of the samples to the
maximum norm on the real line.
It does not depend on the interval, because the grid is regular.
Let $I$ be an interval in a piece.
Since the series is truncated, each value of the interpolant uses finitely many
grid points.
Let $G_j(I)$ be the set of grid points used at some point of $I$.
Let $\widetilde F_j(s)$ be the computed sample values, with
$|\widetilde F_j(s)-\widehat F_j(s)|\le\delta_j$.
Let
\[
\varepsilon\ge\sum_{j=1}^{2}\Bigl(\sup_{t\in I}\bigl|\widehat F_j(t)-(\mathcal I_j\widehat F_j)(t)\bigr|+\Lambda_j\delta_j\Bigr).
\]
The interpolation error in the first term is bounded by the error estimate for the
regularized series~\cite{Qian}.
We use the band $[-\log N_1,\log N_1]$ for $\widehat F_1$ and $[-\beta,\beta]$ for
$\widehat F_2$, where $\beta=\tfrac12\log(N/N_1)$.
That estimate depends on the oversampling factor, the width of the Gaussian, the
truncation, and the bound $\sum_{n\le N}n^{-1/2}\le2\sqrt N$ for $|F_j|$.
Then
\[
U(I):=
\Lambda_1\max_{s\in G_1(I)}|\widetilde F_1(s)|
+
\Lambda_2\max_{s\in G_2(I)}|\widetilde F_2(s)|
+
N^{-1/2}
+\varepsilon
\]
satisfies $U(I)\ge\sup_{t\in I}|F(t)|$.

In the computation, $\Lambda_j$ is replaced by a certified upper bound, and $\varepsilon$ is certified.
All computed quantities below carry explicit worst-case rounding allowances, added to the bounds as in Appendix~\ref{app:impl}.

We start with a certified lower bound $R$ for $|Z(0)|=|\zeta(\tfrac12)|=1.4603\ldots$.
Before testing an interval or cell, we require a point strictly to its left where $|Z|\ge R$.
Let $I=[t_-,t_+]$ with $t_-\ge200$, and let $u<t_-$ be such a point.
Since $\eta$ is decreasing,
\[
2U(I)+\eta(t_-)\le R
\]
implies $|Z(t)|\le R$ for every $t\in I$.
Such an interval cannot contain a champion.
Every $t\in I$ satisfies $|Z(t)|\le R\le|Z(u)|$ with $u<t$.
It is discarded.

On an interval that is not discarded, we compute $Z_N$ from $F$, $\theta$ and the
correction terms in \eqref{B:gN} on a grid of spacing $h$.
Each cell lies inside one piece.
Set $C=32\sqrt N$, as in Corollary~\ref{B:cor:walk}.
By Lemma~\ref{B:lem:twopt}(ii) and \eqref{B:gabcke}, a grid cell $[s,s+h]$ with
\[
\max\bigl(|Z_N(s)|,|Z_N(s+h)|\bigr)+\frac{Ch^{2}}{8}+\frac{0.053}{s^{5/4}}\le R
\]
contains no champion and is discarded.
The remaining cells are halved and tested again.
We repeat this until each surviving cell $J$ is small enough for Arb to settle.
On each such cell, Arb verifies one of three conditions: $Z'\ne0$, $ZZ''>0$, or $ZZ''<0$.
In the first two cases, $|Z|$ has no local maximum on $J$.
In the third, $|Z|$ is strictly concave on $J$, so it has at most one local maximum there.
Arb then decides whether $Z'$ has a zero in $J$ and encloses it if so.
Whenever a computed value gives a certified lower bound for $|Z(t)|$ above $R$, we raise $R$ to that bound.
For $t<200$ we skip the $U(I)$ test and apply Lemma~\ref{B:lem:twopt}(ii) directly to $Z$ with Arb, as in Appendix~\ref{app:twopoint}.

Every champion therefore lies in a cell that is never discarded, and it is found.
Any local maximum that is not found lies in a discarded interval or cell, so its value is at most $|Z(u)|$ for some earlier $u$.
So the champions are the found maxima whose value exceeds $|Z(0)|$ and all earlier found maxima, as verified by their Arb enclosures.
Suppose a found maximum $\lambda$ passes this rule but is not a champion.
Then some $u<\lambda$ has $|Z(u)|\ge|Z(\lambda)|$.
So the first point $w$ at which $|Z|$ attains its maximum on $[0,\lambda]$ satisfies $w<\lambda$.
By the rule, $w\ne0$, so $w$ is a local maximum.
The rule also shows that $w$ is not found, so some earlier point is at least as high.
This contradicts the choice of $w$.
The argument does not use RH.
This search produced the same champions $t_1,\dots,t_{186}$ as Table~\ref{tab:all}.

It remains to show that $|C_0(p)|\le1$ for $0\le p\le1$.
Set $x=2p-1$.
By the symmetry $C_0(1-p)=C_0(p)$, we may take $0\le x\le1$.
Then $C_0(p)=\cos A(x)/\cos B(x)$, where $A(x):=\tfrac{\pi}{2}x^{2}+\tfrac{3\pi}{8}$
and $B(x):=\pi x$.
Since $A(x)-B(x)=\tfrac{\pi}{2}(x-\tfrac12)(x-\tfrac32)$, we have
$0\le B(x)<A(x)<\tfrac{\pi}{2}$ on $[0,\tfrac12)$ and
$\tfrac{\pi}{2}<A(x)<B(x)\le\pi$ on $(\tfrac12,1]$.
The cosine is strictly decreasing on $[0,\pi]$.
So $\cos B(x)>\cos A(x)>0$ on $[0,\tfrac12)$, and $\cos B(x)<\cos A(x)<0$ on $(\tfrac12,1]$.
In both cases $0<C_0(p)<1$.
The bound extends to $x=\tfrac12$ by continuity.

%% file: appendix_E.tex
Let $X_j$ be independent normal random variables with mean $0$ and variance $v_j=\frac12\log\log t_j$, where $t_j>e$ increases and $t_j\sim 2\pi j/\log j$.
Let $f_j$ be the density of $X_j$ and $F_j$ its distribution function.
By independence, the probability that $X_j$ is a record is
\begin{equation}\label{eq:recordprob}
P_j=\int_{\mathbb R}f_j(x)\prod_{k<j}F_k(x)\,dx.
\end{equation}
We will show that $P_j\sim 1/j$.

\textit{Lower bound.} For $x\ge0$, the value of $F_k(x)$ decreases as the variance increases. Thus $F_k(x)\ge F_j(x)$ for $k<j$. It follows that
\[
P_j\ge\int_0^\infty f_j(x)F_j(x)^{j-1}\,dx
=\frac{1-2^{-j}}{j}.
\]

\textit{Upper bound.} Fix $0<\varepsilon<1$ and set $m=\lfloor\varepsilon j\rfloor$. We compare $X_j$ only with $X_m,\ldots,X_{j-1}$. These variables have nearly the same variance as $X_j$.

First, we estimate the difference between $v_j$ and $v_m$. Since $\log t_j-\log t_m=O_\varepsilon(1)$, the mean value theorem gives $v_j-v_m=O_\varepsilon(1/\log j)$.
Also $v_m\sim\frac12\log\log j$.  Thus
\[
\frac{v_j}{v_m}
=1+O_\varepsilon\Bigl(\frac1{\log j\log\log j}\Bigr).
\]
Next, we compare the two densities.  Uniformly for $0\le x\le L_j:=2\sqrt{v_j\log j}$,
\[
\log\frac{f_j(x)}{f_m(x)}
=\frac12\log\frac{v_m}{v_j}
+\frac{x^2}{2v_j}\Bigl(\frac{v_j}{v_m}-1\Bigr)
=O_\varepsilon\Bigl(\frac1{\log\log j}\Bigr).
\]
Thus $f_j(x)=(1+o(1))f_m(x)$ uniformly on this interval.

We now estimate the integral outside this interval. The part with $x<0$ is at most $2^{-j}$, since $F_k(x)\le\frac12$ for $x<0$. The part with $x>L_j$ is at most the probability that $X_j>L_j$, which is $O(j^{-2})$ by the standard bound for the tail of the normal distribution.
Since $F_k(x)\le F_m(x)$ for $x\ge0$ and $k\ge m$, we obtain
\[
\begin{aligned}
P_j
&\le(1+o(1))\int_0^\infty f_m(x)F_m(x)^{j-m}\,dx
+O(j^{-2})\\
&\le\frac{1+o(1)}{j-m+1}.
\end{aligned}
\]

\textit{Conclusion.} Combining the upper and lower bounds, we have
\[
1\le\liminf_{j\to\infty}jP_j
\le\limsup_{j\to\infty}jP_j
\le\frac1{1-\varepsilon}.
\]
Since $\varepsilon$ is arbitrary, we let it tend to 0, and obtain $P_j\sim 1/j$.

Since $P_j\sim 1/j$ and the series $\sum 1/j$ diverges, $\sum_{j\le J}P_j\sim\log J$ as $J\to\infty$. Therefore, the expected number of records below $T$ is
\[
\sum_{t_j<T}P_j\sim\log T,
\]
because the number of indices $j$ for which $t_j<T$ is $\sim T\log T/(2\pi)$.

The convergence in $P_j\sim 1/j$ is slow. At $T=\frontier$, numerical integration of~\eqref{eq:recordprob} gives $jP_j\approx1.26$ for $j=N(T)$, with $N(T)$ as in Section~\ref{sec:size}. As a result, the expected number of records below $T$ is about $55$, although $\log N(T)$ is only about $43$.